\documentclass[12pt]{amsart}

\usepackage{amsmath,amssymb,amsthm,amsfonts,mathtools,fullpage}

\numberwithin{equation}{section}

\usepackage{xcolor,tikz}
\usepackage{needspace}
\usepackage{iftex}
\ifPDFTeX\usepackage{microtype}\fi
\usepackage[hidelinks]{hyperref}
\allowdisplaybreaks[1]
\newtheorem{Theorem}{Theorem}[section]
\newtheorem{Lemma}[Theorem]{Lemma}
\newtheorem{Proposition}[Theorem]{Proposition}
\newtheorem{Corollary}[Theorem]{Corollary}
\newtheorem{Conjecture}[Theorem]{Conjecture}
\newtheorem{Question}[Theorem]{Question}

\newcommand{\ZZ}{\mathbb Z}
\colorlet{revision}{blue}

\newcommand{\proofstep}[2]{%
  \par\addvspace{.75\baselineskip}%
  \noindent\textbf{Step~#1.}\enspace\emph{#2}\par
  \nobreak\smallskip\noindent\ignorespaces}

\title[The Everett--Reed and Hougardy conjectures]
{Minimal counterexamples to the\\ Everett--Reed and Hougardy conjectures}

\author{Hidefumi Ohsugi}
\address{Hidefumi Ohsugi,
Department of Mathematical Sciences,
School of Science,
Kwansei Gakuin University,
Sanda, Hyogo 669-1330, Japan}
\email{ohsugi@kwansei.ac.jp}

\author{Akiyoshi Tsuchiya}
\address{Akiyoshi Tsuchiya,
Department of Information Science,
Faculty of Science,
Toho University,
Funabashi, Chiba 274-8510, Japan}
\email{akiyoshi@is.sci.toho-u.ac.jp}



\begin{document}

\begin{abstract}
We construct an infinite family of minimal counterexamples to both
the Everett--Reed conjecture on perfect contractility and Hougardy's
conjecture on strict quasi-parity.
More precisely, for every $n\ge3$, we exhibit a graph $G_n$ on
$8n$ vertices that contains an induced claw but no odd hole, no
antihole of length at least five and no odd prism.
Although $G_n$ has no even pair, every proper induced subgraph
of $G_n$ is perfectly contractile.
Moreover, we obtain more than $2^n/n$ pairwise nonisomorphic
graphs on $8n$ vertices with these properties.

Every perfectly contractile graph is a strict quasi-parity graph,
but the converse is known to be false. By splitting vertices of $G_n$,
we show that the Everett--Reed conjecture fails even for strict
quasi-parity graphs. For every $m\ge25$, we obtain a minimal
counterexample in this class on $m$ vertices.

We also show that perfect contractility need not be preserved under vertex replication.
Furthermore, we disprove several conjectures of Maffray and of Linhares Sales concerning even pairs and graph decompositions.
Finally, the graphs $G_n$ give negative answers to two
questions of Reed about skew-partitions.
\end{abstract}

\maketitle

\section{Introduction}\label{sec:intro}

All graphs are finite and simple. An \emph{even pair} in a graph $G$
is a pair of nonadjacent vertices $x$ and $y$
such that every induced path between $x$ and $y$ has even length. 
In particular,
if there is no path between $x$ and $y$, then $x$ and $y$ form an even pair.
Contracting
the pair replaces its vertices by one vertex adjacent to the union of
their neighborhoods. A graph is \emph{even-contractile} if a sequence
of even-pair contractions reduces it to a clique. Bertschi~\cite[p.~224]{Bert}
called a graph \emph{perfectly contractile} if every nonempty induced
subgraph is even-contractile.

A \emph{hole} is an induced cycle of length at least five, and an
\emph{antihole} is its complement. A graph is \emph{perfect} if the
chromatic number of every induced subgraph equals its clique number.
By the strong perfect graph theorem~\cite{strongperfect}, this is equivalent
to the absence of odd holes and odd antiholes.

A \emph{prism} consists of two disjoint triangles and three vertex-disjoint
induced paths joining corresponding vertices, with no additional edges.
We call the paths its \emph{legs} and the six vertices of the triangles
its \emph{corners}. The prism is \emph{odd} or \emph{even} according
as all three legs have odd or even length. Throughout, prisms are induced.
In a perfect graph the three legs of a prism have the same parity.

Let $\mathcal A$ be the class of graphs with no odd hole, no antihole
of length at least five and no odd prism. Its members are sometimes
called \emph{Grenoble graphs}~\cite[\S 1.2]{DupontBouillardEtAl2025}. Equivalently,
$\mathcal A$ consists of the perfect graphs with no antihole of
length at least six and no odd prism. Every perfectly contractile
graph belongs to $\mathcal A$~\cite{LinharesSalesMaffrayReed1997,MaffrayTrotignon2006}. At the 1993 DIMACS
workshop on perfect graphs, Everett and Reed proposed the
converse~\cite[Conjecture~5.1]{ChvatalPerfectProblems}
(see also~\cite{EverettEtAl2001}).

\begin{Conjecture}[Everett and Reed {\cite[Conjecture~1.1]{MaffrayTrotignon2006}}]\label{conj:er}
Every graph in $\mathcal A$ is perfectly contractile.
\end{Conjecture}

A graph is \emph{strict quasi-parity} if every noncomplete induced
subgraph has an even pair. In particular, every perfectly contractile graph is
strict quasi-parity~\cite[p.~224, Remark~A]{Bert}. Hougardy
proposed the following description of the minimal obstructions to
strict quasi-parity. Throughout, minimality is with respect to the
induced subgraph order.

\begin{Conjecture}[Hougardy {\cite[Conjecture~1]{Hougardy1995}}]\label{conj:hou}
Every minimal graph that is not strict quasi-parity is an odd hole,
an antihole of length at least seven or the line graph of a bipartite graph.
\end{Conjecture}

Both conjectures hold for planar graphs~\cite{LinharesSalesMaffrayReed1997,LinharesSalesMaffrayReed2008}
and for bull-free graphs~\cite{deFigueiredoMaffrayPorto1997}.
Conjecture~\ref{conj:er} also holds for dart-free graphs~\cite{dartfree}
and for graphs in $\mathcal A$ with no even prism~\cite{MaffrayTrotignon2006}.
Conjecture~\ref{conj:hou} holds for claw-free graphs~\cite{LinharesSalesMaffray1998}
and diamond-free graphs~\cite{KezdyScobee2001}. For a noncomplete graph
in $\mathcal A$, an even pair is known to exist if the graph has no
induced four-cycle~\cite{Maffray2015SquareFree} or no balanced skew-partition~\cite[Theorem~1.2]{AbrishamiChudnovskyTang2025}.

Our first theorem, however, gives a common family of minimal counterexamples
to Conjectures~\ref{conj:er} and~\ref{conj:hou}.

\begin{Theorem}\label{thm:er}
For every $n\ge3$ there is a graph $G_n\in\mathcal A$ on $8n$ vertices
that contains an induced claw $K_{1,3}$ and has no even pair.
In particular, $G_n$ is neither perfectly contractile
nor strict quasi-parity.
However, every proper induced subgraph of $G_n$ is perfectly contractile.
\end{Theorem}

Thus $G_n$ is a minimal counterexample to Conjecture~\ref{conj:er}.
Since every perfectly contractile graph is strict quasi-parity,
$G_n$ is also a minimal obstruction to strict quasi-parity.
Membership in $\mathcal A$ rules out odd holes and antiholes of
length at least five. 
Since the line graph of any graph has no induced claw,
$G_n$ also contradicts Conjecture~\ref{conj:hou}.

We construct $G_n$ in Section~\ref{def:Gn}. Varying the edges between consecutive blocks gives
\[
   M_n=\frac1n\sum_{k=1}^n2^{\gcd(k,n)}>\frac{2^n}{n}
\]
pairwise nonisomorphic graphs satisfying Theorem~\ref{thm:er}
(see Theorem~\ref{thm:marks}). Consequently, within $\mathcal A$, every characterization
of either perfect contractility or strict quasi-parity by forbidden
induced subgraphs must include all $M_n$ graphs on $8n$ vertices
in this family.

\subsection{Vertex splitting and replication}\label{sec:splitrep}

Every perfectly contractile graph is a strict quasi-parity
graph, but Hougardy~\cite{Hougardy2006} showed that the converse fails
in general. Since $G_n$ has no even pair, Theorem~\ref{thm:er} does
not settle whether every strict quasi-parity graph in $\mathcal A$
is perfectly contractile. By splitting vertices of $G_n$, we show
that the Everett--Reed conjecture fails even for strict quasi-parity
graphs.

We call a sequence of even-pair contractions \emph{maximal} if its
last graph has no even pair.

\begin{Theorem}\label{thm:split}
For $n\ge3$ and $8n<m\le11n$, there is a strict quasi-parity graph
$H^*\in\mathcal A$ on $m$ vertices such that every maximal sequence of
even-pair contractions ends at $G_n$ after exactly $m-8n$ steps.
In particular, $H^*$ is not perfectly contractile.
However, every proper induced subgraph of $H^*$ is perfectly contractile.
\end{Theorem}

The intervals $8n<m\le11n$ cover every integer $m\ge25$.
Thus any forbidden induced subgraph characterization of perfect
contractility among strict quasi-parity graphs in $\mathcal A$ must
include a graph on $m$ vertices for each $m\ge25$. For $m=8n+1$,
the next construction gives at least $2^{n-1}$ pairwise nonisomorphic
forbidden graphs (Corollary~\ref{cor:obstructions}).

Linhares Sales and Maffray~\cite[p.~189]{dartfree} observed that
Conjecture~\ref{conj:er} would imply that replicating a vertex
preserves perfect contractility.
We show that replacing a single
vertex by two adjacent copies need not preserve this property.
In our examples, contracting any even pair
after doubling the vertex recovers one of the variants of $G_n$
counted in Theorem~\ref{thm:marks}.

\begin{Theorem}\label{thm:rep}
For every $n\ge3$ there is a perfectly contractile graph $H_n$ on
$8n$ vertices with a vertex $t$ for which the following statements hold.
\begin{itemize}
    \item[{\rm (i)}]
For $r\ge2$, let $D_r$ be the graph obtained from $H_n$
by replacing $t$ by a clique of $r$ vertices, each with
the same neighbors outside the clique as $t$ had in $H_n$.
Then every maximal sequence of even-pair contractions in $D_r$
stops after one step at a noncomplete graph.
In particular, $D_r$ is not perfectly contractile.
    \item[{\rm (ii)}]
Every proper induced subgraph of $D_2$ is perfectly contractile.
\end{itemize}
For each $n$, the construction gives $2^{n-1}$ pairwise nonisomorphic
choices for $H_n$ that remain pairwise nonisomorphic after doubling $t$.
\end{Theorem}

Sections~\ref{sec:er} and~\ref{sec:conseq} prove
Theorems~\ref{thm:er} and~\ref{thm:split}, respectively.
Section~\ref{sec:marks} counts the variants of $G_n$ used in
Section~\ref{sec:rep} to prove Theorem~\ref{thm:rep}.

\subsection{Related conjectures and questions}\label{sec:questions}

In Section~\ref{sec:related} we use $G_n$ and its variants to
disprove five further conjectures and answer two questions of Reed
in the negative. We define each decomposition there before using it.

A vertex is \emph{simplicial} if its neighborhood is a clique.
Maffray proposed finding an even pair in two stages, first by locating
a nonsimplicial vertex outside the set of prism corners and then by
examining its neighborhood.

\begin{Conjecture}[Maffray {\cite[Conjecture~1.7]{ChudnovskyMaffraySeymourSpirkl2018}}]\label{conj:corner}
Every graph in $\mathcal A$ that is not a disjoint union of cliques has
a nonsimplicial vertex that is not a corner of any prism.
\end{Conjecture}

\begin{Conjecture}[Maffray {\cite[Conjecture~1.8]{ChudnovskyMaffraySeymourSpirkl2018}}]\label{conj:nbr}
Let $G$ be a perfect graph with no antihole of length at least six.
If $v$ is nonsimplicial and is not a corner of any prism, then
two neighbors of $v$ form an even pair of $G$.
\end{Conjecture}

Conjecture~\ref{conj:nbr} allows odd prisms. Chudnovsky, Maffray,
Seymour and Spirkl~\cite[Theorem~1.10]{ChudnovskyMaffraySeymourSpirkl2018} proved a version under a
stronger condition on $v$ and the assumption that every proper induced
subgraph is complete or has an even pair. Their corrigendum~\cite{ChudnovskyMaffraySeymourSpirkl2018Corrigendum}
concerns the separate even-pair theorem in~\cite[Theorem~1.6]{ChudnovskyMaffraySeymourSpirkl2018}.
The graph $G_n$ refutes Conjecture~\ref{conj:nbr}, and changing the
edges between the blocks of $G_3$ yields a counterexample to
Conjecture~\ref{conj:corner}.

Linhares Sales proposed three conjectures on the decomposition
of perfectly contractile graphs and their minimal obstructions.

\begin{Conjecture}[Linhares Sales {\cite[\S F.4.a]{AIMPerfectGraphs2004}}]\label{conj:star}
No minimal graph that is not perfectly contractile has a star cutset.
\end{Conjecture}

\begin{Conjecture}[Linhares Sales {\cite[\S F.4.a]{AIMPerfectGraphs2004}}]\label{conj:amalgam}
A graph with a $1$-amalgam is perfectly contractile if and only if
both blocks of the decomposition are perfectly contractile.
\end{Conjecture}

\begin{Conjecture}[Linhares Sales {\cite[\S F.4.a]{AIMPerfectGraphs2004}}]\label{conj:join}
A graph with a $2$-join is perfectly contractile if and only if
both blocks of the decomposition are perfectly contractile.
\end{Conjecture}

The graph $G_n$ has a star cutset. For both a 1-amalgam and a
2-join, we exhibit a graph that fails to be perfectly contractile
even though both blocks are perfectly contractile.

Reed asked two questions about even pairs and skew-partitions.

\begin{Question}[Reed {\cite[\S F.2]{AIMPerfectGraphs2004}}]\label{q:balanced}
If $(A,S)$ is a balanced skew-partition of a perfect graph $G$,
must $S$ contain an even pair of $G$?
\end{Question}

\begin{Question}[Reed {\cite[\S E.8, Question~1]{AIMPerfectGraphs2004}}]\label{q:reed}
Is every perfect graph basic or does it admit a $2$-join or an
even-pair skew-partition?
\end{Question}

For Question~\ref{q:balanced}, $G_n$ has a balanced skew-partition
whose cutset is not a clique, yet $G_n$ has no even pair.
The complement of the 21-vertex graph of Chudnovsky and Seymour
pictured in Trotignon~\cite[p.~157, Fig.~1]{Trotignon2015PerfectGraphs}
was identified as a counterexample to Question~\ref{q:reed}
in an unrefereed report~\cite{UlamAIM0271}.
Theorem~\ref{thm:reed} gives a negative answer within $\mathcal A$
even when every proper induced subgraph is perfectly contractile.

\subsection*{Declaration on the use of generative AI}
ChatGPT (6.3 Astra Pro) and Claude (Fable 5.2) were used for
exploratory discussions of proof strategies, English-language editing,
and \LaTeX{} assistance.
All mathematical arguments and references were verified by the authors.

\subsection*{Acknowledgment}
This work was supported by JSPS KAKENHI Grant Numbers
JP22K13890, JP24K00534, and JP26K00618.

\section{A minimal obstruction with no even pair}\label{sec:er}

We construct $G_n$ from $n$ blocks. 
Each block, together with a suitable vertex of any other block, induces a prism with three legs of length two.
The connections to the neighboring blocks
supply odd induced paths between the ends of each leg. Once any
vertex is deleted, a sequence of contractions can proceed around
the blocks in reverse cyclic order.

\subsection{The construction and the induced odd paths}\label{def:Gn}

We write $G[U]$ for the subgraph of $G$ induced by $U\subseteq V(G)$
and $N(v)$ and $N[v]$ for the open and closed neighborhoods of $v$.
A vertex \emph{sees} another if they are adjacent and \emph{misses}
it otherwise. We measure the length of a path by its number of edges.

Fix $n\ge3$. Arrange $n$ disjoint blocks $B_0,\ldots,B_{n-1}$ in
cyclic order, reading subscripts modulo $n$. Each block has eight vertices.
\[
 B_i=X_i\sqcup Y_i,\qquad X_i=\{a_i,b_i,c_i\},\qquad Y_i=\{p_i,q_i,u_i,v_i,w_i\}.
\]
Take $V(G_n)=\bigsqcup_{i=0}^{n-1}B_i$. The following three rules specify all edges.

(1) In $B_i$ draw the cycle $a_i b_i q_i v_i u_i p_i a_i$
and add $u_iw_i,v_iw_i,w_ic_i$. This gives all nine edges in $B_i$.

(2) For $i\ne j$, put all nine edges between $X_i$ and $X_j$ and
no edges between $Y_i$ and $Y_j$.

(3) For each $i$, first join every vertex of $Y_i$ to every vertex
of $\bigcup_{j\ne i}X_j$. Delete just eight of these edges, four
to the preceding block and four to the next.
\begin{itemize}\setlength{\itemsep}{1pt}\setlength{\parskip}{0pt}
\item At $B_{i-1}$ delete all four edges between $\{p_i,v_i\}$ and $\{a_{i-1},b_{i-1}\}$.
\item At $B_{i+1}$ delete all four edges between $\{q_i,u_i\}$ and $\{a_{i+1},b_{i+1}\}$.
\end{itemize}
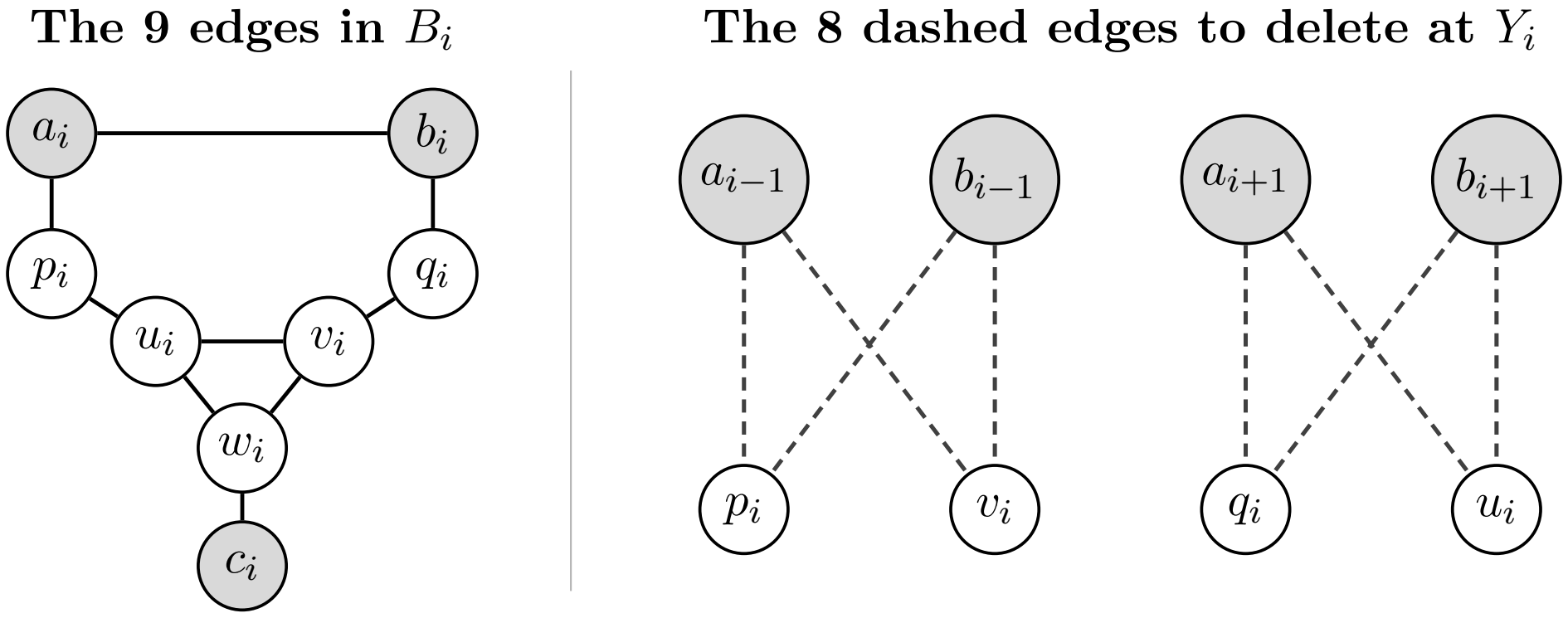
\begin{center}
\begin{tikzpicture}[
    x=1cm,y=1cm,
    vx/.style={circle,inner sep=0pt,minimum size=20pt,font=\small,
      draw,line width=.7pt,fill=white},
    xv/.style={vx,fill=black!15},
    ext/.style={xv,minimum size=29pt},
    missing/.style={draw=black!75,dash pattern=on 3pt off 2pt,line width=.95pt},
    hd/.style={font=\small\bfseries}]
\node[hd] at (0,4.35) {The 9 edges in $B_i$};
\node[hd] at (7,4.35) {The 8 dashed edges to delete at $Y_i$};
\draw[black!30] (2.62,-.12)--(2.62,4.03);
\foreach \z/\x/\y in {a/-1.52/3.53,b/1.52/3.53,c/0/.08}
    \node[xv] (\z) at (\x,\y) {$\z_i$};
\foreach \z/\x/\y in {p/-1.52/2.41,q/1.52/2.41,u/-.69/1.87,v/.69/1.87,w/0/1.02}
    \node[vx] (\z) at (\x,\y) {$\z_i$};
\draw[line width=.9pt] (a)--(b)--(q)--(v)--(u)--(p)--(a) (v)--(w)--(u) (w)--(c);
\foreach \offset/\idx/\lft/\rgt in {5/-/p/v,9/+/q/u}{
  \begin{scope}[xshift=\offset cm]
    \node[ext] (aa) at (-1,3.16) {$a_{i\idx1}$};
    \node[ext] (bb) at ( 1,3.16) {$b_{i\idx1}$};
    \node[vx] (yy) at (-1,.53) {$\lft_i$};
    \node[vx] (zz) at ( 1,.53) {$\rgt_i$};
    \draw[missing] (aa)--(yy) (aa)--(zz) (bb)--(yy) (bb)--(zz);
  \end{scope}}
\end{tikzpicture}
\end{center}

Write $X=\bigcup_i X_i$. For $j\ne i$, each vertex of $Y_i$ sees
all of $X_j$ or just $c_j$. Moreover, the nonneighbors in $Y_i$ of any vertex
of $X_j$ form a stable set.

Rotating the blocks by $k$ positions translates every index by the same
integer $k$ modulo $n$,
\[
 x_i\longmapsto x_{i+k}\qquad
 (x\in\{a,b,c,p,q,u,v,w\}).
\]
This map preserves all three rules and hence is an automorphism of $G_n$.

\begin{Lemma}\label{lem:erpaths}
Every two nonadjacent vertices of $G_n$ are joined by an induced
path of length three or five.
\end{Lemma}
\begin{proof}
For any $i\ne j$, the vertices of $B_i$ together with $w_j$ induce a prism with triangles $a_i b_i w_j$ and
$u_i v_i w_i$ and three legs of length two.

Consider two nonadjacent vertices on different legs. Two midpoints
are joined through the first triangle in three edges.
(For example, $p_i$ and $q_i$ are joined through $p_i a_i b_i q_i$.)
Two end
vertices lie in opposite triangles, so one whole leg and a triangle
edge suffice. 
(For example, $a_i$ and $v_i$ are joined through $a_i b_i q_i v_i$.)
From an end vertex to a midpoint, cross to the third
leg, traverse it, and use the opposite triangle to enter the leg of
the midpoint. This gives a path of length five. 
(For example, $a_i$ and $q_i$ are joined through $a_i w_j c_i w_i v_i q_i$.)
Each of these paths meets each triangle in at most two vertices,
which are consecutive on the path whenever both occur. Since the
prism is induced, none of the paths has a chord.
The three nonadjacent pairs on the same leg are covered by
\[
 a_i\,a_{i+1}\,v_i\,u_i,\qquad b_i\,a_{i-1}\,u_i\,v_i,\qquad
 w_i\,a_j\,a_i\,w_j .
\]
Thus we have treated every nonedge within a block and every nonedge
incident with any $w_j$.

It remains to consider nonadjacent $x\in B_i\setminus\{w_i\}$
and $y\in B_j\setminus\{w_j\}$ with $i\ne j$. By rule (2),
$X_i$ is complete to $X_j$. 
Thus at most one of $x,y$ belongs to $X$.

If one end belongs to $X$, we may assume by symmetry that
$x\in X_i$ and $y\in Y_j\setminus\{w_j\}$.
Since $c_i$ sees
$y$, we have $x\in\{a_i,b_i\}$, so $x$ misses $c_i$. 
As $n\ge3$,
we can choose $k\in\{0,\ldots,n-1\}\setminus\{i,j\}$.
The vertex $w_k$ sees both $x$ and
$c_i$ but misses $y$. Hence $x\,w_k\,c_i\,y$ is an induced path of
length three.

If $x\in Y_i\setminus\{w_i\}$ and $y\in Y_j\setminus\{w_j\}$,
then $x$ sees $c_j$ but misses $c_i$, whereas $y$ sees $c_i$ but
misses $c_j$. Since $c_i$ and $c_j$ are adjacent,
$x\,c_j\,c_i\,y$ is an induced path of length three.
\end{proof}

\subsection{Proper induced subgraphs}\label{sec:ermin}
We now show that every proper induced subgraph of $G_n$
is perfectly contractile. We begin with three elementary
observations that will be used repeatedly throughout the paper.

\begin{Lemma}\label{lem:basic}
Let $x$ and $y$ be distinct vertices of a graph $G$.
\begin{itemize}
    \item[{\rm (i)}]
    An induced path of length at least three between $x$ and $y$
    avoids $N(x) \cap N(y)$.
    \item[{\rm (ii)}]   
    Suppose that $N(x)\subseteq N(y)$.
    Then every induced path between $x$ and $y$ has length two, 
    and hence $x$ and $y$ form an even pair.
    Moreover, contracting $x,y$ simply deletes $x$.
    \item[{\rm (iii)}]
    Suppose that every induced path between $x$ and $y$ has length
    two or four. Then every induced cycle of length $k\ne4$ in the graph
    obtained by contracting $x,y$ is the image of an induced cycle of
    length $k$ in $G$.
\end{itemize}
\end{Lemma}

\begin{proof}
For (i), a common neighbor on such a path would give a chord.
If $N(x)\subseteq N(y)$, then $x,y$ are nonadjacent and every
neighbor of $x$ sees $y$. Now (ii) follows from (i) and the
definition of contraction.

For (iii), consider an induced $k$-cycle $C$ through the new vertex
$z$, and let $s,t$ be the neighbors of $z$ on $C$. All other vertices
of $C-z$ miss both $x$ and $y$. If one of $x,y$ sees both $s,t$,
it can replace $z$ on $C$. Otherwise, interchanging $x,y$ if necessary,
we have $xs,yt\in E(G)$ and $xt,ys\notin E(G)$. Thus
$x\,s\cdots t\,y$ is an induced path of length $k$ in $G$,
which is impossible since $k\ge3$ and $k\ne4$.
\end{proof}

A graph is \emph{weakly chordal} if it contains no hole and no
antihole. A \emph{2-pair} consists of two nonadjacent vertices such
that every induced path between them has length two.
Hayward, Ho\`ang and Maffray~\cite{HHM1989,HHM1990} proved that
every noncomplete weakly chordal graph has a 2-pair and that
contracting any 2-pair preserves weak chordality.
Thus every nonempty weakly chordal graph can be reduced to a clique
by contracting 2-pairs.
\par

\begin{Lemma}\label{lem:reduce}
Every nonempty proper induced subgraph of $G_n$ can be reduced to a
clique by contracting even pairs such that, at each step, every
induced path between the chosen vertices has length two or four.
\end{Lemma}

\begin{proof}
In the first step we reduce each nonempty $X_i$ to a single
vertex or an edge. In the second we make each $B_i$ a clique.
The third step reduces the resulting graph to a clique.

\proofstep{1}{Making each $X_i$ a clique}
Let $B_i,X_i,Y_i$ denote the current vertex sets.
If $X_i$ is already a clique, possibly empty, skip $B_i$ on this
pass. For instance, if only $c_i$ is missing, then $X_i$ is already
the edge $a_i b_i$, although the other seven vertices still contain
a hexagon. We return to the whole block in Step~2.

Start at a block missing a vertex and make one pass in decreasing index order.
Whenever all eight vertices of $B_i$ remain, $B_i$ cannot be the
first block in the pass. Thus $X_{i+1}$ is already a clique.

Since the only edge in the original $X_i$ is $a_ib_i$, the current
$X_i$ fails to be a clique precisely when $c_i$ and at least one of
$a_i,b_i$ remain. 

\medskip
\noindent
{\bf Claim.}
Suppose that $c_i$ and at least one of
$a_i,b_i$ remain. 
We can reduce $X_i$ to a vertex or an edge by the following procedure.
\begin{enumerate}\setlength{\itemsep}{1pt}\setlength{\parskip}{0pt}
\item[(I)]
If all eight vertices remain, use Case~2 below to decide whether
to delete $u_i$ or contract it with $a_i$. Otherwise, go directly to (II).
\item[(II)] Contract $c_i$ with the vertex specified below.
\begin{itemize}
    \item If a vertex was already missing when we reached $B_i$,
    choose a surviving member of $\{a_i,b_i\}$ as in Case~1 below.
    \item If we deleted $u_i$ in (I), choose $b_i$.
    \item If we contracted $u_i$ with $a_i$ in (I),
    choose the resulting vertex.
\end{itemize}
\item[(III)]  Place the new vertex containing $c_i$ in $X_i$.
\end{enumerate}

\medskip

\noindent
{\bf Proof of the claim.}
Write $X=\bigcup_j X_j$ for the current union throughout the pass.
In each block $B_j$ already processed, the only possible new vertex
is the one containing $c_j$. It sees every vertex outside $B_j$,
so by Lemma~\ref{lem:basic} (i) it cannot lie on an induced path of
length at least three with both ends in $B_i$.
The remaining vertices of
the $Y_j$ retain their original adjacencies to all unprocessed blocks.

We now specify the pairs and justify the contractions according to the number of vertices remaining in $B_i$. 
We omit the subscript $i$.

\medskip

\noindent
{\bf Case 1.}
(Fewer than eight vertices remain.)
If exactly one of $a,b$ survives, choose it and $c$. If both survive,
choose $a,c$ when any of $q,v,w$ is missing and $b,c$ otherwise.
In the latter case at least one of $p,u$ is missing.

Within the original block, a path from $a$ or $b$ to $c$ ends in
$u\,w\,c$ or $v\,w\,c$. The induced paths of length at least three are
\[
\begin{array}{c@{\qquad}c@{\qquad}c}
\text{Pair} & \text{Length four} & \text{Length five}\\
\hline
a,c & a\,p\,u\,w\,c & a\,b\,q\,v\,w\,c\\
b,c & b\,q\,v\,w\,c & b\,a\,p\,u\,w\,c
\end{array}
\]
The path of length five
in the chosen row lacks an internal vertex.
Since $c$ sees every outside vertex, only its immediate predecessor
on an induced path of length at least three could lie outside.
Such a vertex would miss the start ($a$ or $b$) and hence, by rules (2) and (3),
see only $c$ in the block, leaving no possible predecessor.
Thus every induced path between the chosen vertices has length two
or four. Contracting the pair leaves $X_i$ a vertex if only one of
$a,b$ survived and an edge if both survived.

\medskip

\noindent
{\bf Case 2.}
(All eight vertices remain.)
If $x\in\{a_{i+1},b_{i+1}\}$ survives uncontracted, it sees
$X\setminus\{x\}$ 
since $X_{i+1}$ is a clique and distinct
$X_j$ are complete to each other.
It sees $p,v,w$ but
misses $u$, so $N(u)\subseteq N(x)$.
By Lemma~\ref{lem:basic} (ii),
we may contract $u$ onto $x$, thereby deleting $u$. This breaks
the path $b\,a\,p\,u\,w\,c$
in the second row of the table, so we can now contract $b,c$
as in Case~1.

Suppose neither $a_{i+1}$ nor $b_{i+1}$
survives uncontracted. By rules (2) and (3), $a$ originally
saw all of $X\setminus X_i$ and $u$ missed only $a_{i+1},b_{i+1}$ there.
Now $X_{i+1}$ is empty or consists of a single vertex, $c_{i+1}$ or its image.
This vertex, if present, sees $u$. An induced path of length at
least three from $u$ to $a$ avoids their common neighbors $p$ and
all of $X\setminus X_i$. It therefore starts with $u\,v$ or $u\,w$.
In the first case the next two vertices must be $q,b$, and $b$ sees
$a$. In the second case $w$ forces $c$, followed by a vertex $t$
outside the block. Since $c$ sees every outside vertex, the path
must return to the block immediately. By rules (2) and (3), $t$
cannot see $b$ without seeing $a$, so it must go directly to $a$.
The only possibilities are
\[
              u\,v\,q\,b\,a,\qquad u\,w\,c\,t\,a .
\]

Contract $u,a$ to $z$. Both miss $c$, so $z$ misses $c$ as well.
Suppose an induced path from $z$ to $c$ of length at least three
ends in $r\,s\,c$. The only neighbor of $c$ in $B_i$ is $w$.
Since $uw$ was an edge, $zw$ would be a chord if $s=w$.
Thus $s$ lies outside $B_i$.

Had $s$ seen $a$ before the contraction, $zs$ would now be a chord.
Thus $s$ missed $a$, whereas every vertex of $X_j$ for $j\ne i$ saw $a$,
including those formed by earlier contractions. Hence $s\in Y_j$ for some $j\ne i$. By rule (2),
$s$ misses all of $Y_i$, and by rule (3) it misses $b$ as well as $a$.
Thus its only neighbor in $B_i$ is $c$, forcing $r$ outside $B_i$ too.
But $c$ sees every outside vertex, so $rc$ is a chord, a contradiction.
All induced paths between $z$ and $c$ therefore have length two,
and we contract this pair. Either way $X_i$ is now an edge.

\medskip

This proves the claim. Once the pass is complete, all the $X_i$
are cliques. Since distinct $X_i$ are complete to each other,
$X=\bigcup_i X_i$ is a clique.

\proofstep{2}{Making each block $B_i$ a clique}

We first make each $Y_i$ complete to $X\setminus X_i$ by deleting
appropriate vertices of $Y_i$. This lets us choose
even pairs within each block separately.
We then make each block weakly chordal using at most one further
contraction per block and reduce each nonempty block to a clique
by contracting 2-pairs.

\proofstep{2.1}{Making each $Y_i$ complete to $X\setminus X_i$}
Suppose $y\in Y_i$ misses $x\in X_j$ for some $j\ne i$.
Every neighbor of $y$ in $X$ sees $x$ since $X$ is a clique.
All other neighbors of $y$ lie in $Y_i$. Since $c_j$ and its image
under any contraction see all of $Y_i$, the vertex $x$ must be an
uncontracted $a_j$ or $b_j$. By rule (3), the vertices of $Y_i$
missed by $x$ form a subset of $\{p_i,v_i\}$ or $\{q_i,u_i\}$.
This set is stable and contains $y$, so every neighbor of $y$ in
$Y_i$ sees $x$ as well. Thus $N(y)\subseteq N(x)$, and contracting
$y$ with $x$ deletes $y$.
Repeat until no such $y$ remains. 

\medskip
\noindent
{\bf Claim.}
An even pair in $B_i$ is an even pair in the whole graph,
and every induced path between its ends that leaves $B_i$ has
length two.

\medskip

\noindent
{\bf Proof of the claim.}
Every vertex of $X\setminus X_i$
now sees all of $B_i$, and every vertex of $Y_j$ with $j\ne i$ sees
precisely $X_i$ in $B_i$.
Let $P$ be an induced path of length at least three with both ends
in $B_i$. It avoids $X\setminus X_i$ since these vertices see both
ends. If $P$ enters some $Y_j$ with $j\ne i$, it must return to $B_i$
on leaving $Y_j$, since distinct $Y$-sets are anticomplete. The
vertices just before and after this visit would both lie in the
clique $X_i$, giving a chord. Hence $P$ stays in $B_i$.
This proves the claim.

\medskip

Whenever we contract a pair within $B_i$, we place the new vertex
in $X_i$ if either end belongs to $X_i$, and in $Y_i$ otherwise.
Since its neighborhood is the union of the two neighborhoods, this
preserves the adjacencies between blocks described above.
It also keeps $X$ a clique, so the claim applies after each such
contraction.

\proofstep{2.2}{Making each block weakly chordal}
Let $F$ be the current graph on $B_i$ and omit the subscript $i$.
The only changes within the block were vertex deletions and the
contractions in Step~1. Since every induced path in the block is
induced in the whole graph, Lemma~\ref{lem:basic} (iii) applies to
each contraction. Thus every triangle or hole in $F$ lifts to an
induced cycle of the same length in the original block, and distinct
cycles have distinct lifts.

The original block has just one triangle, $uvw$, and just one hole,
the hexagon $a\,b\,q\,v\,u\,p\,a$. To see this, note that $c$ has
degree one and that the other two neighbors of $w$ are adjacent.
Thus $F$ has at most one triangle and its only possible hole is
the image of this hexagon. An antihole of length at least six
contains at least two triangles, on vertices $1,3,5$ and $2,4,6$
in the cyclic order of its complement. Since an antihole of
length five is itself a hole, $F$ is weakly chordal unless the
hexagon survives.

Suppose the hexagon survives and retain its labels for the six
images. 
\begin{itemize}
    \item 
    If Step~1 merged vertices in this block, then $F$ has at
most six vertices, since a merger removes one vertex and a block
starting with eight vertices loses two in Step~1. Thus $F$ is the
hexagon itself. 
\item 
If there was no merger, $c$ is absent since the
clique $X_i$ contains $a,b$. The only possible extra vertex is
$w$, which forms a triangle on the edge $uv$.
Since the two neighbors of $w$ are adjacent, no induced $a,u$-path
can use $w$ even when it is present. 
\end{itemize}
In both cases the only induced $a,u$-paths in $F$ are
\[
                 a\,p\,u \qquad\text{and}\qquad a\,b\,q\,v\,u .
\]
By Step~2.1 we may contract $a,u$ to $z$. This leaves the four-cycle
$z\,b\,q\,v\,z$, the pendant edge $zp$ and possibly the triangle
$zvw$. Neither $p$ nor $w$ can lie on a hole or an antihole, so the
block is now weakly chordal.

\proofstep{2.3}{Contracting 2-pairs within each block}
By the theorem of Hayward, Ho\`ang and Maffray, we can now reduce
each nonempty block to a clique by contracting 2-pairs. By
Step~2.1 each of these pairs is also a 2-pair in the whole graph.
\par

\proofstep{3}{Reducing the whole graph to a clique}
For each $y\in Y_i$, the set $N[y]=X\cup Y_i$ is now a clique.
Thus an induced cycle of length at least four would lie entirely
in $X$, which is itself a clique. The graph is therefore chordal
and hence weakly chordal. Contracting 2-pairs reduces it to a
clique, as required.
\end{proof}

\begin{proof}[Proof of Theorem~\ref{thm:er}]
The vertices $c_0,w_0,w_1,w_2$ induce a claw with center $c_0$, so
$G_n$ is noncomplete. 
By Lemma~\ref{lem:erpaths}, $G_n$ has no even pair.
Hence $G_n$ is neither perfectly contractile nor strict quasi-parity.

By Lemma~\ref{lem:reduce}, every nonempty proper induced subgraph
of $G_n$ is even-contractile. Thus every proper induced subgraph
of $G_n$ is perfectly contractile and hence belongs to $\mathcal A$.

Consequently, if $G_n$ contains an odd hole, an antihole of length
at least five or an odd prism as an induced subgraph, then it must
itself be one of these graphs. This is impossible since all three
types of graphs are claw-free. Hence $G_n\in\mathcal A$.
\end{proof}

\section{Vertex splitting and maximal contraction sequences}\label{sec:conseq}

We split vertices of $G_n$ and then delete edges so that only copies of
the same vertex form even pairs. Contracting these pairs recovers $G_n$.

\begin{proof}[Proof of Theorem~\ref{thm:split}]
We construct a graph on $m$ vertices from $G_n$ in two steps.

\proofstep{1}{Splitting the vertices $c_i$}
Replace each $c_i$ by a stable set $Z_i$ of copies of $c_i$.
Keep the other $7n$ vertices and the edges between them.
Since $8n<m\le 11n$, we can choose $1\le |Z_i|\le 4$
with $\sum_i |Z_i|=m-7n$.

Like $c_i$ in $G_n$, each copy in $Z_i$ is adjacent only to $w_i$
in its own block and to every vertex in every other block.
In particular, we add all edges between $Z_i$ and $Z_j$ for $i\ne j$.

\proofstep{2}{Deleting edges to ensure minimality}
Without any deletions, one copy from each $Z_i$ together with the
other $7n$ vertices would induce $G_n$, a proper induced subgraph
that is not perfectly contractile. Put
\[
 P_i=\{u_{i-1},q_{i-1},v_{i+1},p_{i+1}\}.
\]
At this point $P_i$ is complete to $Z_i$. If $|Z_i|>1$, assign
a distinct $t_z\in P_i$ to each $z\in Z_i$. Keep $t_z z$ and
delete all edges from $t_z$ to $Z_i\setminus\{z\}$.
Delete no other edges. Unassigned vertices of $P_i$ still see
all of $Z_i$.

When we contract two copies in $Z_i$, each vertex assigned to
either copy sees only the new vertex in the resulting $Z_i$.
To cover intermediate graphs as well, we allow the copies
$z\in Z_i$ with $|Z_i|>1$ to receive pairwise disjoint nonempty
sets $T_z\subseteq P_i$ in Step~2. For each $t\in T_z$ we keep
only $tz$ among the edges from $t$ to $Z_i$.
Let $H$ be any graph obtained in this way, including intermediate
graphs. Write $H^*$ for the initial graph on $m$ vertices, in which
$T_z=\{t_z\}$ whenever $|Z_i|>1$ and $z\in Z_i$.
We now determine the even pairs of $H$.

\medskip

\noindent
{\bf Claim.}
The even pairs of $H$ are exactly the pairs of copies in a
common $Z_i$.

\medskip

\noindent
{\bf Proof of Claim.}
By the construction in Section~\ref{def:Gn}, the sets $P_i$ are
pairwise disjoint stable sets. Each $t\in P_i$ misses $a_i,b_i$
and all of $Y_i$, whereas $c_i$ sees every vertex outside $B_i$.
Hence $N_{G_n}[t]\subseteq N_{G_n}[c_i]$.
Let $\pi\colon V(H)\to V(G_n)$ send each copy in $Z_i$ to $c_i$
and fix all other vertices.

First we show that $x, y \in Z_i$ with $x \ne y$ form an even pair.
Consider an induced path $P$ in $H$ between $x$ and $y$.
If $P = x t t' \cdots y$ has length at least three,
then $t$ sees $x$ but $t$ misses $y$.
By Step~2, $t \in P_i$ and $t$ is
assigned to $x$.
Since $t$ sees only $x$ in $Z_i$ and $P_i$ is stable, the next
vertex $t'$
lies outside $Z_i\cup P_i$. 
By $N_{G_n}[t]\subseteq N_{G_n}[c_i]$, $\pi(t')$ is adjacent to $c_i$ in $G_n$. Since $t'\notin P_i$, Step 2 leaves $t'$ adjacent to every copy in $Z_i$. Hence the edge $xt'$ is a chord of $P$, a contradiction.
Thus every induced path between the two copies has length two.

Now let $x$ and $y$ be nonadjacent vertices of $H$ that do not lie in a common $Z_i$. We show that they are joined by an induced odd path.

If $\pi(x)$ and $\pi(y)$ are adjacent in $G_n$, we may write
$x=z\in Z_i$ and $y=t\in P_i$ after interchanging $x,y$ if necessary.
Let $z' \in Z_i$ be the copy to which $t$ was assigned.
Since $w_i$ sees both $z$ and $z'$ and misses $t$,
the path $z\,w_i\,z'\,t$ is induced and has length three in $H$.

Suppose instead that $\pi(x)$ and $\pi(y)$ are nonadjacent in $G_n$.
First work in $G_n$. By Lemma~\ref{lem:erpaths}, there is an
induced path $P$ of length three or five from $\pi(x)$ to $\pi(y)$.
We want to replace each $c_i$ on $P$ by a copy so as to preserve
every edge of $P$ and obtain the prescribed ends $x,y$.
Since $C=\{c_0,\ldots,c_{n-1}\}$ is a clique, the induced path $P$
contains at most two vertices of $C$, and if there are two, they
are consecutive. If $P$ avoids $C$, it is already an induced path
from $x$ to $y$ in $H$.

Fix $c_i$ on $P$. The only edges incident with $c_i$ that can
restrict our choice in Step~2 are of the form $c_it$ with $t\in P_i$.
If $P$ contains such an edge and $t$ is internal, then its other
neighbor on $P$ sees $c_i$ by $N_{G_n}[t]\subseteq N_{G_n}[c_i]$,
giving a chord. Hence $t$ is an end of $P$ and $c_i$ is internal.
If both neighbors of $c_i$ on $P$ belonged to $P_i$, they would
therefore be the two ends of $P$. This would give a path of length
two, whereas $P$ has length at least three. Thus at most one edge
of $P$ restricts the choice of a copy of $c_i$.

Now replace each $c_i$ on $P$ by a copy $z_i\in Z_i$.
If $c_i = \pi(x)$ (resp.~$c_i=\pi(y)$), then use $x$ (resp.~$y$) in $Z_i$.
For an internal $c_i$, choose a copy adjacent to $t$ if $P$ contains
$c_it$ with $t\in P_i$, and any copy otherwise. Step~2 leaves every
$t\in P_i$ with at least one neighbor in $Z_i$.
This preserves all edges of $P$ with exactly one end in $C$.
Edges with both ends outside $C$ are unchanged.
If $P$ contains both $c_i$ and $c_j$, we must also preserve $c_ic_j$.
Apply the rule to $c_i$ and $c_j$ to obtain $z_i\in Z_i$ and $z_j\in Z_j$,
respectively. Step~1 added all edges between $Z_i$ and $Z_j$, and
Step~2 deleted none of them. Thus $z_i$ and $z_j$ are adjacent
regardless of which copies we chose.
This preserves every edge of $P$.
Since $\pi$ maps edges of $H$ to edges of $G_n$, any chord
would give a chord of $P$. Thus $P$ lifts to an induced odd
path of the same length from $x$ to $y$ in $H$.

Thus the even pairs of $H$ are exactly the pairs of copies in a
common $Z_i$, as desired. 

\medskip

\noindent
{\bf Claim.}
$H^*$ is not even-contractile.

\medskip

\noindent
{\bf Proof of Claim.}
Contracting two copies in a
common $Z_i$ replaces their assigned sets
by their union. If at least two copies remain, their assigned sets
are still nonempty and pairwise disjoint. A sole remaining copy
recovers all the adjacencies of $c_i$.
Starting from $H^*$, each contraction therefore reduces the total
number of copies by one until every $Z_i$ is a singleton. At that
point the graph is $G_n$, which has no even pair. Every maximal
sequence thus stops after exactly $\sum_i(|Z_i|-1)=m-8n$ steps,
so $H^*$ is not even-contractile, as desired.

\medskip

Let $F$ be a nonempty proper induced subgraph of $H^*$.

\medskip

\noindent
{\bf Claim.}
$F$ is even-contractile.

\medskip

\noindent
{\bf Proof of Claim.}
 In $H^*$,
merge the copies in each nonempty set $Z_i\cap V(F)$ into a single
vertex $c_i$, leaving all vertices outside $F$ untouched. At each
step, taking the induced subgraph on the images of $V(F)$ gives
the same graph as performing the mergers directly in $F$, since
a contraction takes the union of the two neighborhoods. Every
induced path in this subgraph is also induced in the larger graph.
Thus the same pairs are even in the successive graphs obtained
from $F$.

Let $F'$ be the graph obtained from $F$ by these mergers. It
differs from $G_n[V(F')]$ only by missing edges $c_it$ with $t\in P_i$.
For each such edge, every neighbor of $t$ in $F'$ is adjacent to
$c_i$ in $G_n$ by $N_{G_n}[t]\subseteq N_{G_n}[c_i]$. None belongs
to $P_i$, since $P_i$ is stable. Thus none of these adjacencies
to $c_i$ was lost, and $N_{F'}(t)\subseteq N_{F'}(c_i)$. Contract
$t$ onto $c_i$, thereby deleting $t$. These inclusions persist under
further deletions.

If $V(F')=V(G_n)$, then
$F$ meets every $Z_i$ and 
contains every vertex outside the copy sets. 
Since $F$ is proper, it omits a copy $z$ from some $Z_i$ with $|Z_i|>1$. The vertex $t_z$ survives in $F'$ but misses $c_i$, so the preceding procedure deletes \(t_z\).

Whether or not $F'$ had all the original vertices, we are left
with a proper induced subgraph of $G_n$. Lemma~\ref{lem:reduce}
now shows that $F$ is even-contractile, as desired.

\medskip

Since $F$ was arbitrary, every proper induced subgraph of $H^*$ is
perfectly contractile. Also $m>8n$, so some $Z_i$ contains an even
pair. Hence $H^*$ is strict quasi-parity. 
For any $z\in Z_0$, the
vertices $z,w_0,w_1,w_2$ induce a claw in $H^*$. As in the proof of
Theorem~\ref{thm:er}, it follows that $H^*\in\mathcal A$.
\end{proof}

\section{An exponential family of minimal counterexamples}\label{sec:marks}

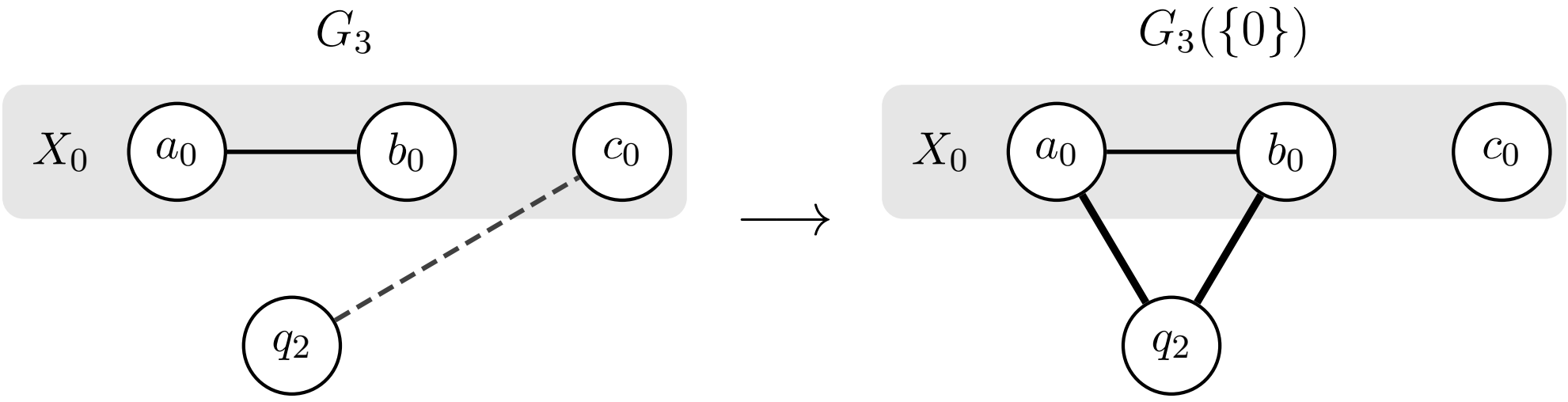
\begin{figure}[!ht]
\centering
\begin{tikzpicture}[
  dot/.style={circle,draw,fill=white,inner sep=0pt,
              minimum size=23pt,line width=.8pt,font=\small},
  fixed/.style={draw,line width=1.05pt}]
\foreach \k/\shift in {0/0,1/7.35}{
  \begin{scope}[xshift=\shift cm]
    \fill[black!10,rounded corners=5pt] (-2.48,1.06) rectangle (3.24,2.18);
    \node[font=\small] at (-1.99,1.62) {$X_0$};
    \node[dot] (a) at (-1.02,1.62) {$a_0$};
    \node[dot] (b) at ( .90,1.62) {$b_0$};
    \node[dot] (c) at (2.70,1.62) {$c_0$};
    \node[dot] (q) at (-.06,0) {$q_2$};
    \draw[fixed] (a)--(b);
    \ifnum\k=0
      \draw[black!75,dash pattern=on 4pt off 2pt,line width=1.15pt] (q)--(c);
      \node at (.38,2.62) {$G_3$};
    \else
      \draw[line width=1.8pt] (a)--(q)--(b);
      \node at (.38,2.62) {$G_3(\{0\})$};
    \fi
  \end{scope}
}
\node[font=\large] at (4.055,1.02) {$\longrightarrow$};
\end{tikzpicture}
\caption{The dashed edge is deleted and the two thick edges are added.}\label{fig:mark}
\end{figure}

By rule (3), $q_{i-1}$ in the preceding block $B_{i-1}$ sees only $c_i$ in $X_i=\{a_i,b_i,c_i\}$.
For $S\subseteq\ZZ/n\ZZ$, obtain $G_n(S)$ from $G_n$ by replacing
$q_{i-1}c_i$ with $q_{i-1}a_i$ and $q_{i-1}b_i$ for each $i\in S$.
The changes are independent since the sets $\{q_{i-1}\}\cup X_i$ are pairwise disjoint.
For example, $B_2$ precedes $B_0$ in $G_3$. On the four vertices of Figure~\ref{fig:mark},
two disjoint edges become a triangle $q_2a_0b_0$ and an isolated vertex $c_0$ in $G_3(\{0\})$.
For $i\in S$, the neighbors of $q_{i-1}$ outside $X_i$ are still
\[
 D_i=\{b_{i-1},v_{i-1}\}\cup\bigcup_{j\notin\{i-1,i\}}X_j .
\]
This set is complete to $X_i$. In particular,
\begin{align} \label{eq:ohsugi_kun}
N[q_{i-1}]\subseteq N[a_i]\cap N[b_i]  \mbox{ in }
G_n(S).   
\end{align}

\Needspace{8\baselineskip}
\begin{Theorem}\label{thm:marks}
For every $S\subseteq\ZZ/n\ZZ$, $G_n(S)$ satisfies the conditions of Theorem~\ref{thm:er}.
Moreover, $G_n(S)\cong G_n(T)$ if and only if $T=S+k=\{i+k:i\in S\}$
for some $k\in\ZZ/n\ZZ$.
Let $M_n$ be the number of isomorphism classes of graphs $G_n(S)$
as $S$ ranges over all subsets of $\ZZ/n\ZZ$. Then
\begin{align} \label{eq:bs}
 M_n=\frac{1}{n}\sum_{k=1}^{n}2^{\gcd(k,n)}>\frac{2^n}{n}.
\end{align}
\end{Theorem}

\begin{proof}
First, we show that $G_n(S)$ has no even pairs.
Let $x, y$ be two nonadjacent vertices of $G_n(S)$.
We exhibit an induced odd path between $x$ and $y$.

Each prism $B_i\cup\{w_j\}$ ($j\ne i$) in Lemma~\ref{lem:erpaths}
is unchanged since it avoids $X_{i+1}$ and $\{q_k : 0 \le k \le n-1, k \ne i\}$.
No $q_k$ occurs internally on any of the three paths joining the ends
of a leg or on either of the last two paths in the proof of
Lemma~\ref{lem:erpaths}. Thus the same induced odd paths work
if $x, y \notin$
$\{q_{i-1}:i\in S\}$.

Suppose that $x = q_{i-1}$ for some $i \in S$.
Since $q_{i-1}$ is the midpoint of a leg of the prism
on $B_{i-1}\cup\{w_j\}$ ($j\ne i-1$), the proof of Lemma~\ref{lem:erpaths}
gives induced odd paths within this prism from 
$x$ to $y$
if $y \in B_{i-1} \cup \{w_j\}$.
If $y$ belongs to $B_i \setminus \{w_i\}$, use
\[
 q_{i-1}\,a_i\,w_{i+1}\,c_i,\qquad
 q_{i-1}\,b_{i-1}\,u_i\,p_i,\qquad
 q_{i-1}\,a_i\,c_{i-1}\,y\quad(y\in\{q_i,u_i,v_i\}).
\]
Thus we may assume that
$y \notin B_{i-1} \cup B_i \cup \{w_j : 0 \le j \le n-1\}$.
Since $q_{i-1}$ is adjacent to every
vertex of $X_j$,
we have 
$y\in Y_j\setminus\{w_j\}$
for some $j\notin\{i-1,i\}$.
For these we use
\[
\left\{
\begin{array}{cc}
    q_{i-1}\,c_j\,a_{i-1}\,y, & \qquad \mbox{ if } i-1\in S \mbox{ and } y=q_{i-2},\\
    q_{i-1}\,c_j\,c_{i-1}\,y, & \qquad \mbox{ otherwise.}
\end{array}
\right.
\]

We next prove minimality.
Let $F$ be a nonempty proper induced subgraph of $G_n(S)$.
Suppose that $i\in S$ and that $F$ contains $q_{i-1},c_i$ but neither $a_i$ nor $b_i$.
In $G_n(S)$ the neighbors of $q_{i-1}$ are precisely the vertices of
$D_i\cup\{a_i,b_i\}$, and every vertex of $D_i$ is adjacent to $c_i$. Hence
\[
 N_F(q_{i-1})=D_i\cap V(F)\subseteq N_F(c_i).
\]
By Lemma~\ref{lem:basic} (ii), we may
contract $q_{i-1}$ onto $c_i$, which amounts to deleting $q_{i-1}$.
Do this for every such $i\in S$.

Let $U$ be the set of vertices left after these deletions.
Then
\begin{align}   \label{eq:initial deletion}
i \in S, \  q_{i-1},c_i\in U
\quad \Longrightarrow \quad
\{a_i,b_i\} \cap U \ne \emptyset
\end{align}
We will use this fact after the first pass.

Compare the graphs on $U$ before and after changing the edges,
\[
 H_0=G_n[U],\qquad H=G_n(S)[U].
\]
It remains to show that $H$, obtained from $F$ by the deletions above,
is even-contractile. Apply Step~1 of the proof of Lemma~\ref{lem:reduce}
to the nonempty proper induced subgraph $H_0$ of $G_n$. We will make
$X$ a clique in $H$ by contracting the same pairs in the same order.

Start at a block missing a vertex and proceed in decreasing index order.
Write $H_0,H$ for the current graphs and $X_i,Y_i$ for the current
vertex sets. This pass leaves every $q_j$ untouched. Each operation
either deletes $u_i$ or merges two vertices of $B_i$ into a vertex
of $X_i$. Since a merged vertex inherits the union of the two
neighborhoods, as long as we perform the same operations in both
graphs, the only adjacencies that can differ are those between
$q_{j-1}$ and the current vertices of $X_j$ for $j\in S$.
In particular the two graphs agree within each block.

Assuming the same operations so far, we show that the next pair
chosen in $H_0$ is also an even pair in $H$.

If we delete $u_i$ in $H_0$, then $N_{H_0}(u_i)\subseteq N_{H_0}(x)$
for some uncontracted $x\in\{a_{i+1},b_{i+1}\}$. The edge changes
leave the neighbors of $u_i$ unchanged and can only add neighbors to $x$. Thus
\[
 N_H(u_i)=N_{H_0}(u_i)\subseteq N_{H_0}(x)\subseteq N_H(x),
\]
so contracting $u_i$ onto $x$ also deletes $u_i$ in $H$.

Now suppose the procedure contracts two vertices in $B_i$.
The possible pairs are
\[
 \{a_i,c_i\},\qquad \{b_i,c_i\},\qquad \{u_i,a_i\},\qquad \{z_i,c_i\},
\]
where $z_i$ results from merging $u_i$ and $a_i$.
Since both vertices lie in $B_i$, they are nonadjacent in $H$ as well.
Let $P$ be an induced path of length at least three in $H$ between
the chosen vertices. We use two observations to show that $P$ is
also an induced path in $H_0$.
\begin{itemize}
    \item[(i)]
    $P$ avoids $X\setminus X_i$. 
    
    For each of the three pairs containing
$c_i$, all vertices of $X\setminus X_i$ are common neighbors of the ends.
We choose $\{u_i,a_i\}$ only when neither $a_{i+1}$ nor $b_{i+1}$
survives uncontracted. By rule (3) these were the only vertices of
$X\setminus X_i$ that $u_i$ missed in $G_n$. Now $X_{i+1}$ is empty
or consists of $c_{i+1}$ or its image. Thus $u_i$ also sees all of
$X\setminus X_i$ in this case. In each case a common neighbor on
$P$ would give a chord.
\item[(ii)]
If $i\in S$, then $P$ avoids $q_{i-1}$. 

One end $d$ of $P$
is $a_i$ or $b_i$ or the image of one of them. If $q_{i-1}$ is
present, the inclusion \eqref{eq:ohsugi_kun}
gives
\[
 N_H[q_{i-1}]\subseteq N_H[d],
\]
since deletions and contractions avoiding $q_{i-1}$ preserve this
inclusion. Starting from $d$, we could encounter $q_{i-1}$ only
immediately after $d$ because they are adjacent. But then the next
vertex would also see $d$, giving a chord.
\end{itemize}

For each $j\in S$, the path $P$ therefore avoids $X_j$ by (i) if
$j\ne i$, and avoids $q_{i-1}$ by (ii) if $j=i$. Hence $H_0$ and $H$
agree on all adjacencies among the vertices of $P$. Thus $P$ is
induced in $H_0$ and has length four by Step~1 of the proof of
Lemma~\ref{lem:reduce}. The chosen pair is therefore even in $H$ too.
This justifies the entire pass.

Now $X$ is a clique in both graphs. Consider any edge $q_{j-1}c_j$
deleted in forming $G_n(S)$ with both ends in $U$. 
From \eqref{eq:initial deletion}, $\{a_{j},b_{{j}}\} \cap U \ne \emptyset$.
After the first pass, $c_j$ has the same image as a vertex in $\{a_j,b_j\} \cap U$. Since $q_{j-1}$ sees both $a_j$ and $b_j$ in $G_n(S)$, it sees this common image in $H$.
Hence every edge of the current graph $H_0$ is also an edge of $H$.

Suppose $y\in Y_i$ misses $x\in X_j$ in $H$, where $j\ne i$.
Then $y$ also misses $x$ in $H_0$. The argument at the start of Step~2.1 of the proof of Lemma~\ref{lem:reduce} gives
\[
 N_{H_0}(y)\subseteq N_{H_0}(x)\subseteq N_H(x).
\]
Every additional neighbor of $y$ in $H$ belongs to $X$ and differs
from $x$, so it sees $x$ since $X$ is a clique.
Hence $N_H(y)\subseteq N_H(x)$, and we may contract $y$ onto $x$
to delete $y$ in $H$.

We now work only in $H$. These inclusions persist under deletions
of other vertices, so we can delete every such $y$. All edges between
distinct blocks are now present except those between $Y_i$ and $Y_j$.
Inside each $B_i$ we have the graph obtained after the first pass in
$H_0$ with some vertices of $Y_i$ possibly deleted.
Thus the claim in Step~2.1 of the proof of Lemma~\ref{lem:reduce}
applies in $H$, and Steps~2.2 and~2.3 reduce each nonempty block
to a clique. Step~3 then reduces the whole graph to a clique.
Thus $F$ is
even-contractile.
Since $F$ was arbitrary, every proper induced subgraph of $G_n(S)$
is perfectly contractile.

The edge changes preserve the claw induced by $c_0,w_0,w_1,w_2$.
As in the proof of Theorem~\ref{thm:er}, it follows that
$G_n(S)\in\mathcal A$.

Let $\varphi$ be an isomorphism from $G_n(S)$ to $G_n(T)$.
We first show that $\varphi$ maps each block to a block.
By rules (1)--(3) and the edge changes above, in either graph
each of $a_i,b_i$ misses at most four vertices outside $B_i$,
and $c_i$ misses at most one. Their degrees within $B_i$ are $2,2,1$,
respectively, so every vertex of $X$ has degree at least $8n-10$.
Every vertex of $Y_i$ has at most three neighbors in $B_i$ and at most
$3(n-1)$ outside it, so its degree is at most $3n$.
Since $8n-10>3n$ for $n\ge3$ and $\varphi$ preserves degrees,
we have $\varphi(X)=X$.

Since the sets $Y_i$ induce connected graphs with no edges between them,
they are the vertex sets of the components left after deleting $X$.
Thus $\varphi(Y_i)=Y_{\sigma(i)}$ for a permutation $\sigma$ of
$\ZZ/n\ZZ$.
Each vertex of $X_i$ has exactly one neighbor in $Y_i$, whereas
each vertex of $X_j$ with $j\ne i$ has at least three.
Since $\varphi$ preserves the number of neighbors in each corresponding
component, we have
\[
 \varphi(X_i)=X_{\sigma(i)},\qquad
 \varphi(B_i)=B_{\sigma(i)}.
\]

For $i\ne j$, let $e_S(i,j)$ count the edges between $Y_i$ and $X_j$
in $G_n(S)$. The isomorphism gives $e_S(i,j)=e_T(\sigma(i),\sigma(j))$.
Rule (3) removes four of the fifteen possible edges when $j=i\pm1$
and keeps all fifteen otherwise. The only change in $G_n(S)$ is that
$q_i$ has two neighbors in $X_{i+1}$ instead of one if $i+1\in S$. Thus
\[
 e_S(i,j)=
 \begin{cases}
  12 & j=i+1,\quad i+1\in S,\\
  11 & j=i+1,\quad i+1\notin S,\\
  11 & j=i-1,\\
  15 & j\notin\{i-1,i,i+1\}.
 \end{cases}
\]

For each $i$, the two indices $j$ for which $e_S(i,j)$ is $11$ or $12$
are $i-1$ and $i+1$. Similarly, the two indices $\ell$ for which
$e_T(\sigma(i),\ell)$ is $11$ or $12$ are $\sigma(i)-1$ and $\sigma(i)+1$.
Since $e_S(i,j)=e_T(\sigma(i),\sigma(j))$, we have
\[
 \{\sigma(i-1),\sigma(i+1)\}=\{\sigma(i)-1,\sigma(i)+1\}.
\]
This equality alone does not determine which of the two indices on
the right is $\sigma(i+1)$.

If $S=\emptyset$, no ordered pair has count $12$ in either graph,
so $T=\emptyset$.

Suppose $S\ne\emptyset$ and choose $i$ with $i+1\in S$. Then
$e_T(\sigma(i),\sigma(i+1))=e_S(i,i+1)=12$. Since
$e_T(\sigma(i),\sigma(i)-1)=11$, we must have $\sigma(i+1)=\sigma(i)+1$.
Apply the set equality above with $i+1$ in place of $i$.
Since $\sigma(i)=\sigma(i+1)-1$, the other index $\sigma(i+2)$
must be $\sigma(i+1)+1$.
Continuing around the cycle gives $\sigma(r)=r+k$ for all $r$,
where $k=\sigma(i)-i$. Hence
\[
 r\in S
 \iff e_S(r-1,r)=12
 \iff e_T(r+k-1,r+k)=12
 \iff r+k\in T,
\]
which proves $T=S+k$.

Conversely, if $T=S+k$, the rotation $x_i\mapsto x_{i+k}$ gives an
isomorphism from $G_n(S)$ to $G_n(T)$.

It remains to count the orbits of the cyclic group acting by translation
on the subsets of $\ZZ/n\ZZ$. For $1\le k\le n$, the permutation
$i\mapsto i+k$ has $\gcd(k,n)$ cycles, each of length $n/\gcd(k,n)$.
A subset is fixed if and only if it is a union of these cycles.
Hence translation by $k$ fixes $2^{\gcd(k,n)}$ subsets.
Averaging these counts over $k=1,\ldots,n$ gives 
\eqref{eq:bs}
by Burnside's lemma. The term for $k=n$ is $2^n$, and all other terms
are positive.
\end{proof}

\section{Replication and perfect contractility}\label{sec:rep}

In a \emph{clique replication} of $G$, each vertex is replaced by a
nonempty clique. Two distinct replacement cliques are complete to
one another if the original vertices were adjacent and anticomplete
otherwise. We call replacing a single vertex by two adjacent copies
\emph{doubling} that vertex. When all cliques have the same size $r$,
the replication is \emph{uniform} and gives the lexicographic product
$G\circ K_r$.

Copies of the same vertex have identical closed neighborhoods, so
an induced path between nonadjacent vertices uses at most one copy
of each vertex. It therefore projects to an induced path of the same
length in $G$. Conversely, every induced path of positive length in
$G$ lifts with any prescribed copies of its ends.

No two vertices of a hole, an antihole of length at least five
or an odd prism have identical closed neighborhoods. Any such induced
subgraph in a replication would therefore project isomorphically to
an induced subgraph of the original graph.
Hence both $\mathcal A$
and the class of weakly chordal graphs are closed under clique
replication.

\begin{proof}[Proof of Theorem~\ref{thm:rep}]
Choose $S$ containing $0$ and put
\[
 J=G_n(S),\qquad t=q_{-1},\qquad H=J-tb_0 .
\]
Denote this graph $H$ by $H_n(S)$, and in particular write
$H_n=H_n(\{0\})=G_n-tc_0+ta_0$.
In $H$, $N(t)\subseteq N(b_0)$, so $t,b_0$ form an even pair.
In any induced subgraph containing both, their contraction simply
deletes $t$. The result, like any induced subgraph missing either
vertex, is a proper induced subgraph of $J$. Thus $H$ is perfectly
contractile by Theorem~\ref{thm:marks}.

To see that this even pair is unique, consider any nonadjacent
pair in $J$. Since $N_J[t]\subseteq N_J[b_0]$, an induced path in
$J$ using $tb_0$ must have $t$ as an end. For pairs with end $t$,
the induced odd paths given for $i=0$ in the proof of
Theorem~\ref{thm:marks} avoid $tb_0$. Thus every nonadjacent pair
of $J$ still has an induced odd path in $H$.

Replace $t$ in $H$ by a clique of size $r\ge2$. By projection the
only even pairs join $b_0$ to a copy of $t$. Contracting any one
of them adds precisely the remaining copies to the neighborhood
of $b_0$, giving $J$ with $t$ replaced by a clique of size $r-1$.
This graph has no even pair and $a_0,c_0$ are still nonadjacent.

We now prove minimality when $r=2$.
Take a nonempty proper induced subgraph. If at most one copy
remains, use $H$. If both copies and $b_0$ remain, one contraction
gives a proper induced subgraph of $J$. Suppose both copies remain
but $b_0$ is absent. Suppose first that $a_0$ is absent and $c_0$
is present. In the projection, the neighbors of $t$ belong to
$D_0\subseteq N_H(c_0)$. Hence either copy and $c_0$ form an even
pair by the path projection property. Contracting one copy onto
$c_0$ adds precisely the edge from $c_0$ to the other copy, undoing
the change at index $0$. The result is an induced subgraph of
$G_n(S\setminus\{0\})$ missing $b_0$.

Otherwise project the two copies to $t$ and apply the proof of
Theorem~\ref{thm:marks} to this proper induced subgraph of $J$.
The preliminary deletions and first pass leave $t$ untouched.
After that pass $t$ sees every remaining vertex of $X$ outside
$B_{-1}$, since $X_0$ is empty or $a_0$ survives, possibly merged
with $c_0$.
Thus Step~2.1 of the proof of Lemma~\ref{lem:reduce}
does not delete $t$ either.
Contractions avoiding both copies preserve equality of their closed
neighborhoods and commute with projection. Thus all these contractions
lift, leaving the two copies in place.

If the projected block $B_{-1}$ is not weakly chordal, Step~2.2
of the proof of Lemma~\ref{lem:reduce} contracts the images of
$a_{-1}$ and $u_{-1}$. Neither is $t=q_{-1}$, so this contraction
also lifts. The projected block is now weakly chordal in either
case. Since doubling $t$ preserves weak chordality, we can apply
Step~2.3 directly to the doubled block. We reduce the other blocks
as in Steps~2.2 and~2.3 and finish by Step~3.

There are $2^{n-1}$ subsets $S$ of $\ZZ/n\ZZ$ containing $0$,
since we may include or omit each of the other $n-1$ indices.
We show that the corresponding graphs $H_n(S)$ are pairwise nonisomorphic.

Let $0\in S\cap T$ and let $\varphi$ be an isomorphism from $H_n(S)$
to $H_n(T)$. Isomorphisms preserve induced paths and their lengths,
so they map even pairs to even pairs. Since $\{t,b_0\}$ is the unique
even pair in each graph, $\varphi$ maps this set to itself. Adding the
edge between these two vertices in both graphs therefore makes the same
map $\varphi$ an isomorphism from $G_n(S)$ to $G_n(T)$.

We now apply the argument recovering the indices in the proof of
Theorem~\ref{thm:marks} to this isomorphism. In both graphs with the edge
restored, $X$ consists precisely of the vertices of degree greater than
$3n$, so $\varphi(X)=X$. Of the two vertices $t=q_{-1}\in Y_{-1}$
and $b_0\in X_0$, only $b_0$ belongs to $X$. Hence $\varphi(b_0)=b_0$.

Since $0\in S$, the set $S$ is nonempty. The same proof shows that
there is a $k\in\ZZ/n\ZZ$ such that
\[
 \varphi(B_i)=B_{i+k}\quad\text{for all }i,\qquad T=S+k.
\]
In particular, $\varphi(B_0)=B_k$. Since $\varphi$ fixes $b_0\in B_0$,
we have $b_0\in B_k$ as well. The blocks are disjoint, so $k=0$
and hence $T=S$.

Finally, let $\psi$ be an isomorphism between the graphs obtained
from $H_n(S)$ and $H_n(T)$ by doubling $t$. Write $t',t''$ for the
copies of $t$.
In each graph the only even pairs are $\{b_0,t'\}$ and $\{b_0,t''\}$.
Thus $\psi$ fixes their common vertex $b_0$ and maps the set
$\{t',t''\}$ of the other two ends to itself. Delete $t'$ from the
first graph and $\psi(t')$ from the second. Identifying each surviving
copy with $t$, we obtain an isomorphism from $H_n(S)$ to $H_n(T)$ by
restricting $\psi$. Thus $S=T$ by the preceding argument.
We obtain $2^{n-1}$ isomorphism classes both before and after doubling.
\end{proof}

Uniform replication behaves differently for even-contractility.
If $G$ is even-contractile then $G\circ K_r$ is even-contractile for
every $r\ge1$. For each contraction of $x,y$ in $G$, match their
two cliques bijectively and contract the matched pairs in turn.
Fix a remaining matched pair. 
Every vertex formed by contracting an earlier pair in this matching sees both ends. 
Thus any induced path of length at least three between them avoids these vertices 
and projects to an induced $x,y$-path of the same length. Hence the remaining pair is even.
After the $r$ steps
we have the uniform replication of the contracted graph.
In particular, $H_n\circ K_2$ is
even-contractile, yet fails to be perfectly contractile since it
contains the example of Theorem~\ref{thm:rep} with $r=2$.

Each graph $G_n(S)$ in Theorem~\ref{thm:marks} belongs to $\mathcal A$
and is minimal both among graphs that are not perfectly contractile
and among graphs that are not strict quasi-parity. For either property,
a forbidden induced subgraph that occurs in $G_n(S)$ must therefore
be $G_n(S)$ itself. This proves the bound $M_n$ stated after
Theorem~\ref{thm:er}. If we restrict attention to strict quasi-parity
graphs, we obtain the following bounds for perfect contractility.

\begin{Corollary}\label{cor:obstructions}
Let $\mathcal F$ be a family of graphs such that a strict quasi-parity
graph in $\mathcal A$ is perfectly contractile if and only if it
contains no member of $\mathcal F$ as an induced subgraph. Then $\mathcal F$
contains a graph of every order $m\ge25$. Moreover, for every $n\ge3$
it contains at least $2^{n-1}$ pairwise nonisomorphic graphs of order $8n+1$.
\end{Corollary}
\begin{proof}
Let $\mathcal C$ be the class of strict quasi-parity graphs in $\mathcal A$.
Let $M\in\mathcal C$ be minimal among the graphs that are not perfectly
contractile. By hypothesis, $M$ contains a member of $\mathcal F$ as
an induced subgraph. Every proper induced subgraph of $M$ belongs to
$\mathcal C$ and is perfectly contractile, so none is isomorphic to a
member of $\mathcal F$. Thus $\mathcal F$ contains $M$ up to isomorphism.

The examples in Theorem~\ref{thm:split} give the first assertion.
For the second, fix $n\ge3$. For each $S\subseteq\ZZ/n\ZZ$ containing
$0$, let $D_S$ be obtained by doubling $t$ in the graph $H_n(S)$
from the proof of Theorem~\ref{thm:rep}. Since $H_n(S)$ is perfectly
contractile, it belongs to $\mathcal A$. As $\mathcal A$ is closed
under replication, $D_S\in\mathcal A$.

The graph $D_S$ has an even pair and every proper induced subgraph
of $D_S$ is perfectly contractile. Hence $D_S$ is strict quasi-parity
and belongs to $\mathcal C$. Contracting any even pair of $D_S$ leaves
a noncomplete graph with no even pair, so $D_S$ is not perfectly
contractile. Thus each $D_S$ is a minimal obstruction in $\mathcal C$,
so $\mathcal F$ contains it up to isomorphism. There are $2^{n-1}$
choices of $S$, and Theorem~\ref{thm:rep} shows that the resulting
graphs of order $8n+1$ are pairwise nonisomorphic.
\end{proof}

\section{Further counterexamples}\label{sec:related}

\subsection{The neighborhood of a single vertex}\label{sec:neighborhood}

A \emph{cutset} of $G$ is a set $S$ of vertices such that $G-S$ is
disconnected. It is a \emph{star cutset} if some vertex of $S$ is
adjacent to every other vertex of $S$. The neighborhood of $c_0$ in
$G_n$ yields counterexamples to conjectures of Maffray and Linhares Sales.

\begin{Corollary}\label{cor:vertex}
For every $n\ge3$, the graph $G_n$ is a counterexample to
Conjectures~\ref{conj:nbr} and~\ref{conj:star}.
\end{Corollary}
\begin{proof}
By Theorem~\ref{thm:er}, $G_n$ is perfect, contains no antihole and is
a minimal obstruction to perfect contractility. The vertices $w_0,w_1,w_2$
are pairwise nonadjacent neighbors of $c_0$, so $c_0$ is nonsimplicial.
Moreover,
\[
 G_n-N[c_0]=G_n[\{a_0,b_0,q_0,v_0,u_0,p_0\}]\cong C_6 .
\]
Every prism in $G_n$ is even. If $c_0$ were a corner, the opposite
triangle would lie in this hexagon, which is impossible.
Yet $G_n$ has no even pair, contrary to Conjecture~\ref{conj:nbr}.

Finally, put $S=N[c_0]\setminus\{p_1\}$. The vertex $p_1$ sees $c_0$
and misses the entire hexagon. Thus $G_n-S$ consists of the hexagon
and the isolated vertex $p_1$, so $S$ is a star cutset centered at $c_0$.
This contradicts Conjecture~\ref{conj:star}.
\end{proof}

We next consider Question~\ref{q:balanced}.
A \emph{skew-partition} of $G$ is a partition $(A,S)$ of $V(G)$
such that $G[A]$ and $\overline G[S]$ are both disconnected.
We call $S$ the \emph{cutset}. The partition is \emph{balanced}
if both of the following conditions hold~\cite[\S 2]{AbrishamiChudnovskyTang2025}.
\begin{enumerate}
\item[(a)] Every induced path of length at least two in $G$ with
ends in $S$ and interior in $A$ has even length.
\item[(b)] Every induced path of length at least two in $\overline G$
with ends in $A$ and interior in $S$ has even length.
\end{enumerate}

For the literal form of the question, consider the
four-vertex path. As noted by Lagoutte and Trunck~\cite{LagoutteTrunck2016}, its
two middle vertices form the cutset of a balanced skew-partition.
They are adjacent, so they cannot form an even pair. In $G_n$, however, we
can require that the cutset is not a clique and that the entire
graph has no even pair.

\begin{Proposition}\label{prop:balanced}
For $S=N_{G_n}[c_0]\setminus\{p_1\}$, the partition
$(V(G_n)\setminus S,S)$ is balanced and $S$ is not a clique.
\end{Proposition}
\begin{proof}
The cutset $S$ contains the stable set $\{w_0,w_1,w_2\}$.
Let $A=V(G_n)\setminus S$. As in the proof of
Corollary~\ref{cor:vertex}, $G_n[A]$ consists of the hexagon and
the isolated vertex $p_1$. The vertex $c_0$ is isolated in
$\overline{G_n}[S]$. Thus $(A,S)$ is a skew-partition.
Since paths of length two have even length, it suffices to check
(a) and (b) for induced paths of length at least three.

In $G_n$, an induced path of length at least three with ends in $S$
and interior in $A$ has its interior on the hexagon.
Neither end can be $c_0$, so closing the path through $c_0$ gives
an induced cycle. Since $G_n$ is perfect, the path has even length.

In $\overline{G_n}$, an induced path of length at least three with
ends in $A$ and interior in $S$ has both ends on the hexagon, since
they are adjacent in $G_n$. Its interior avoids the isolated vertex
$c_0$ of $\overline{G_n}[S]$. Closing the path through $c_0$ again shows
that its length is even. Thus $(A,S)$ is balanced.
\end{proof}

\subsection{A graph in which every vertex is a prism corner}\label{sec:corner}

In $G_3$, the vertex $c_0$ satisfies the conclusion of
Conjecture~\ref{conj:corner}. We modify only the edges between
blocks to obtain a counterexample.

\begin{Theorem}\label{thm:corner}
There is a connected noncomplete graph in $\mathcal A$ on $24$ vertices
in which every vertex is a corner of an induced prism.
\end{Theorem}
\begin{proof}
Delete all edges between distinct blocks of $G_3$ (Section~\ref{def:Gn}).
For each $i\in\ZZ/3\ZZ$, join $B_{i-1}$ to $B_i$ as follows.
\begin{itemize}\setlength{\itemsep}{1pt}\setlength{\parskip}{0pt}
\item Join each of $a_{i-1},b_{i-1}$ to all eight vertices of $B_i$.
\item Join every vertex of $\{c_{i-1}\}\cup Y_{i-1}$ to all three vertices of $X_i$.
\end{itemize}
Add no other edges. The resulting graph $W$ has $24$ vertices and $129$ edges.
Each block is connected and there are edges between every pair of
blocks, so $W$ is connected. It is not complete since $a_0$ and
$c_0$ are nonadjacent.

Fix $i$ and let $x\in\{c_{i-1}\}\cup Y_{i-1}$.
By
construction
\[
 N_W(x)\cap B_i=X_i=\{a_i,b_i,c_i\}.
\]
The subgraph $W[B_i\cup\{x\}]$ is therefore a prism. Its two
triangles $a_i b_i x$ and $u_i v_i w_i$ are joined by the three legs
\[
 a_i p_i u_i,\qquad b_i q_i v_i,\qquad x c_i w_i.
\]
Thus $a_i,b_i,u_i,v_i,w_i$ are corners of this prism.
The remaining vertices $c_i,p_i,q_i$
all belong to $\{c_i\}\cup Y_i$. Taking each in turn as $x$ for
the next block $B_{i+1}$ makes it a corner of the corresponding prism.

It remains to verify that $W\in\mathcal A$.
We first show that if a forbidden configuration occurs in $W$, then
all but at most one of its vertices lie in a single block. To do so,
we use star cutsets.

Suppose that $W$ contains 
$H$ as an induced subgraph,
where $H$ is
an odd hole, an antihole or an odd prism. 
We treat a prism with all three legs of
length one as an antihole of length six. Let $J=\overline H$ if $H$
is an antihole and $J=H$ otherwise. Then $J$ is a cycle on at least
five vertices or a prism on at least eight vertices, with maximum
degree two or three, respectively. Thus every vertex of $J$ has
degree less than $|V(J)|/2$.

The graph $J$ has no star cutset. Indeed, delete any vertex $v$
together with any subset of its neighbors. A cycle leaves a path.
In a prism, if $v$ is internal to a leg, the remaining parts of
that leg are connected through the other two legs. If $v$ is a
corner, every remaining vertex can reach what remains of the
opposite triangle.

In $W$ the neighborhoods in $B_i$ of vertices outside $B_i$ are
nested, since each is $\{a_i,b_i\}$, $X_i$ or $B_i$. In the other
direction, the neighborhoods outside $B_i$
of vertices in $B_i$ are
\begin{align*}
    N_W(a_i) \setminus B_i &= N_W(b_i) \setminus B_i = B_{i-1} \cup B_{i+1},\\
    N_W(c_i) \setminus B_i &= B_{i-1} \cup X_{i+1},\\
        N_W(y) \setminus B_i &= \{a_{i-1},b_{i-1}\} \cup X_{i+1} \mbox{ for } y \in Y_i,
\end{align*}
and hence
\[
N_W(a_i) \setminus B_i = N_W(b_i) \setminus B_i
\supsetneq 
N_W(c_i) \setminus B_i 
\supsetneq
N_W(y) \setminus B_i  \mbox{ for } y \in Y_i.
\]

Taking induced subgraphs preserves the ordering by inclusion, and complementation reverses it.

Suppose that at least two vertices of $J$ lie in $B_i$ and at least
two lie outside it. Denote these two sets by $S,T$ so that
$|S|\le |T|$. 
Since $|S|+|T|=|V(J)|$, we have $|T|\ge |V(J)|/2$.
By the nesting property, some $s\in S$ satisfies
\[
 N_J(y)\cap T\subseteq N_J(s)\cap T\qquad(y\in S).
\]
Deleting $\{s\}\cup(N_J(s)\cap T)$ therefore removes every edge
between $S$ and $T$. Both sides retain vertices, since $|S|\ge2$
and $|T|\ge |V(J)|/2>|N_J(s)|$. This gives a star cutset of $J$,
a contradiction.

Since $H$ has at least five vertices and there are only three blocks,
some $B_i$ contains at least two vertices of $H$. If at least two
vertices of $H$ also lay outside $B_i$, then, as $V(H)=V(J)$,
there would be at least two vertices of $J$ on each side of $B_i$.
We have just ruled this out. Thus at most one vertex of $H$ lies
outside $B_i$.

If $V(H)\subseteq B_i$, then $W[B_i]=G_3[B_i]$, so $H$ is an induced
subgraph of $G_3$, contrary to Theorem~\ref{thm:er}.

Now let $x$ be the unique vertex of $H$ outside $B_i$. If
$N_W(x)\cap B_i$ were $B_i$ or $\{a_i,b_i\}$, then $x$ would be
universal or simplicial in $H$, respectively. Neither is possible,
so $N_W(x)\cap B_i=X_i$. Thus $H$ is an induced subgraph of the prism
$W[B_i\cup\{x\}]$ described above. This prism is isomorphic to
$G_3[B_i\cup\{w_j\}]$ for $j\ne i$, again contradicting
Theorem~\ref{thm:er}.
\end{proof}

\subsection{Perfectly contractile blocks}\label{sec:decomp}

We use the same pair of adjacent copies to disprove
Conjectures~\ref{conj:amalgam} and~\ref{conj:join}.
We follow the definitions of 1-amalgams and 2-joins
in the AIM problem list~\cite[\S F.4.a]{AIMPerfectGraphs2004}.
For completeness, we describe how to construct the blocks
of each decomposition
(see also Cornu\'ejols~\cite[Ch.~10]{Cornuejols2001}).

A \emph{1-amalgam} is a partition of $V(G)$ into $V_1,V_2,K$,
where $|V_i|\ge2$, with nonempty sets $U_i\subseteq V_i$.
Every vertex of $U_1$ is adjacent to every vertex of $U_2$,
and there are no other edges between $V_1$ and $V_2$.
The set $K$ is a possibly empty clique complete to
$U_1\cup U_2$. There are no restrictions on edges from $K$ to
$V_i\setminus U_i$. 
Choose $x_1\in U_1$ and $x_2\in U_2$.
We call the induced subgraphs
\[
G[V_1\cup K\cup\{x_2\}]\quad\text{and}\quad
G[V_2\cup K\cup\{x_1\}]
\]
the \emph{blocks of the decomposition}.

Now, we give a counterexample to Conjecture~\ref{conj:amalgam}.
\begin{Corollary}\label{cor:ama}
There is a graph $D$ that is not perfectly contractile but admits a $1$-amalgam whose two
blocks are perfectly contractile.
\end{Corollary}

\begin{proof}
    Fix $S\subseteq\ZZ/n\ZZ$ with $0\in S$ and recall
the notation from the proof of Theorem~\ref{thm:rep}.
\[
 J=G_n(S),\qquad t=q_{-1},\qquad H=J-tb_0.
\]
Put $A=N_H(t)$. Since $0\in S$, the vertex $t$ sees both $a_0$ and
$b_0$ in $J$, so $a_0\in A$ after deleting $tb_0$. By the proof of
Theorem~\ref{thm:rep}, $H$ is perfectly contractile and
$A\subseteq N_H(b_0)$.

Let $D$ be obtained from $H$ by doubling $t$ into adjacent copies
$t',t''$. Set
\[
 K=\emptyset,\qquad V_1=U_1=\{t',t''\},\qquad
 V_2=V(H)\setminus\{t\},\qquad U_2=A.
\]
Both $t'$ and $t''$ have neighborhood $A$ in $V_2$, so this is
a 1-amalgam. Taking $x_2=a_0$ gives the triangle $K_3$ on
$t',t'',a_0$ as the first block. Taking $x_1=t'$ gives $D-t''$
as the second block, which is $H$ upon renaming $t'$ as $t$.
Both blocks are perfectly contractile, yet $D$ is not even-contractile
by Theorem~\ref{thm:rep}. 
\end{proof}

We turn to Conjecture~\ref{conj:join}.
For a \emph{$2$-join}, partition $V(G)$ into two sides $V_1,V_2$.
Choose disjoint nonempty attachment sets $U_i,W_i\subseteq V_i$
and put $R_i=V_i\setminus(U_i\cup W_i)$, possibly empty.
The edges between the sides consist of two complete bipartite graphs,
one between $U_1$ and $U_2$ and one between $W_1$ and $W_2$.
There are no other edges between the sides.

For each $i$, the graph $G[V_i]$ must contain an induced path from
$U_i$ to $W_i$ with all internal vertices in $R_i$, but must not
itself be such a path. Choose a shortest such path $P_i$. 
Then we call the induced subgraphs
\[
 G[V_1\cup V(P_2)]\quad\text{and}\quad G[V_2\cup V(P_1)]
\]
the \emph{blocks of the decomposition}.

Adding one vertex to $D$ constructed in the proof of Corollary~\ref{cor:ama}
gives a counterexample to Conjecture~\ref{conj:join}.

\begin{Corollary}\label{cor:twojoin}
Let $D,t',t''$ and $b_0$ be as in the proof of Corollary~{\rm \ref{cor:ama}} and let
$L$ be the graph on $8n+2$ vertices obtained by
adding a vertex $s$ adjacent precisely to $t',t''$ and $b_0$
to $D$.
Then $L$ admits a $2$-join with
both blocks perfectly contractile, but $L$ itself is not perfectly
contractile.
\end{Corollary}

\begin{proof}
Take the following sides and attachment sets.
\[
\begin{aligned}
 V_1&=\{t',t'',s\}, & U_1&=\{t',t''\}, & W_1&=\{s\},\\
 V_2&=V(H)\setminus\{t\}, & U_2&=A, & W_2&=\{b_0\}.
\end{aligned}
\]
In $H$, the vertex $t$ is still adjacent to $a_0$ but no longer
adjacent to $b_0$, so $a_0\in A$ and $b_0\notin A$. Thus $U_2,W_2$ are nonempty and disjoint.
Here $R_1=\emptyset$ and $R_2=V_2\setminus(A\cup\{b_0\})$.

The neighbors of each of $t',t''$ in $V_2$ are precisely the vertices
of $A$, and the only neighbor of $s$ in $V_2$ is $b_0$. Thus the
crossing edges are all the edges between $U_1$ and $U_2$ and the
single edge $sb_0$ between $W_1$ and $W_2$.

In $L[V_1]$ the edge $t's$ joins $U_1$ to $W_1$.
Since $a_0\in A\subseteq N_H(b_0)$, the edge $a_0b_0$ joins
$U_2$ to $W_2$ in $L[V_2]$. Both paths have length one and hence
no internal vertices. Moreover, $L[V_1]$ contains the triangle
$t',t'',s$ and $L[V_2]$ contains the triangle $u_0,v_0,w_0$.
Neither side is itself a path. Thus the partition is a 2-join.
Both paths are shortest, so take $P_1=t's$ and $P_2=a_0b_0$.
The blocks of the decomposition are
\[
 \begin{aligned}
 L_1&=L[V_1\cup V(P_2)]=L[\{t',t'',s,a_0,b_0\}],\\
 L_2&=L[V_2\cup V(P_1)]=L-t''.
 \end{aligned}
\]

The graph $L_1$ (drawn in Figure~\ref{fig:Lone})
is weakly chordal
and hence perfectly contractile.
\begin{figure}[!ht]
\centering
\begin{tikzpicture}[
  pt/.style={circle,inner sep=0pt,minimum size=19pt,font=\small,
    draw,line width=.8pt}]
\node[pt] (t1) at (0,1.19) {$t'$};
\node[pt] (t2) at (0,0) {$t''$};
\node[pt] (b) at (0,-1.19) {$b_0$};
\node[pt] (s) at (-1.38,0) {$s$};
\node[pt] (a) at (1.38,0) {$a_0$};
\draw[line width=.95pt] (s)--(t1)--(a) (s)--(t2)--(a)
  (s)--(b)--(a) (t1)--(t2);
\end{tikzpicture}
\caption{$L_1$}\label{fig:Lone}
\end{figure}

Next, we show that $L_2$ is perfectly contractile.
Relabeling $t'$ as $t$ in $L_2$ gives $H$ with a new vertex $s$
adjacent precisely to $t,b_0$. Let $F$ be any nonempty induced
subgraph of $L_2$. 
The remaining vertices other than $s$ induce a subgraph of $H$.
Since $H$ is perfectly contractile, 
$F$ is perfectly contractile if $s \notin V(F)$.
Thus we may assume that
$s \in V(F)$.
If both $t$ and $b_0$ remain, then
\[
 N_F(t)=(A\cup\{s\})\cap V(F)
 \ \subseteq\ (N_H(b_0)\cup\{s\})\cap V(F)=N_F(b_0),
\]
so contracting the even pair $t,b_0$ deletes $t$. 
Thus we may assume that $s$
has at most one neighbor in $F$.
 If a vertex $x$ is at distance two from $s$,
then $N(s)\subseteq N(x)$, so we may delete $s$ by
Lemma~\ref{lem:basic} (ii). Otherwise the component of $s$ is a
clique of order one or two. The other components, if any, 
are perfectly contractile and
can be
reduced together to a clique since no path between their vertices
meets the component of $s$. The resulting disjoint union of cliques
is weakly chordal and hence even-contractile. This proves that
$L_2$ is perfectly contractile.

On the other hand, the induced subgraph $L-s=D$ is not even-contractile
by Theorem~\ref{thm:rep}. Hence $L$ is not perfectly contractile.
\end{proof}

\subsection{Even-pair skew-partitions}\label{sec:join}

Proposition~\ref{prop:balanced} gives a balanced skew-partition of
$G_n$. Question~\ref{q:reed}, by contrast, asks for a different kind of skew-partition.
An \emph{even-pair skew-partition} is a skew-partition $(A,S)$
in which $S$ splits into two nonempty sets complete to one another,
and any two nonadjacent vertices in either set form an even pair of $G$.

We use the basic classes in Trotignon~\cite[pp.~141--142]{Trotignon2015PerfectGraphs}.
A \emph{double-split graph} has a partition into pairs
$P_1,\ldots,P_k,Q_1,\ldots,Q_\ell$ with $k,\ell\ge2$. The $P_i$
are the edges of an induced matching. The $Q_j$ are the edges of
an induced matching in the complement. Between each $P_i$ and $Q_j$ there
are exactly two disjoint edges. A \emph{doubled graph} is an induced
subgraph of a double-split graph. A graph is \emph{basic} if it is
bipartite, the line graph of a bipartite graph, the complement of
a graph of either kind, or doubled. This includes the original basic
classes of~\cite[pp.~52--53]{strongperfect}.

The following theorem gives a negative answer to Question~\ref{q:reed}.
\begin{Theorem}\label{thm:reed}
For every $n\ge3$, the graph $G_n$ is nonbasic and admits no
clique cutset, no $2$-join and no even-pair skew-partition.
\end{Theorem}

\begin{proof}
First we show that $G_n$ is not basic.
Both $G_n$ and $\overline{G_n}$ contain triangles and induced claws.
In $G_n$ use $u_0,v_0,w_0$ and the claw in the proof of
Theorem~\ref{thm:er}. In the complement use $w_0,w_1,w_2$
and the claw with center $p_1$ and leaves $u_0,v_0,w_0$.
This excludes the first four classes of basic graphs
since bipartite graphs contain
no triangle and line graphs contain no induced claw.
Suppose now that $G_n$ is doubled. Restrict the partition of a
double-split graph containing $G_n$ as an induced subgraph to
$V(G_n)$. 
Let $P$ and $Q$ consist of the surviving vertices in the
pairs $P_i$ and $Q_j$, respectively. By the first two conditions,
every vertex of $G_n[P]$ or $\overline{G_n}[Q]$ has degree at most one
in its respective graph, even if only one member of a pair survives.
Hence each of the three triangles $\{u_i,v_i,w_i\}$, $0\le i\le2$,
meets $Q$. Since there are no edges between these triangles, choosing
one vertex of $Q$ from each gives a triangle in $\overline{G_n}[Q]$,
a contradiction.

We next exclude a 2-join in $G_n$. The set $C=\{c_0,\ldots,c_{n-1}\}$
is a clique. By rules (2) and (3), every vertex of $B_i$ is adjacent
to $c_j$ for all $j\ne i$.
Suppose there is a 2-join with sides $V_1,V_2$ and attachment sets
$U_i,W_i$ as in Section~\ref{sec:decomp}. Since $n\ge3$, we may
interchange the sides so that $|C\cap V_2|\ge2$.
Take any $x\in V_1$, say $x\in B_j$. Since $C\cap V_2$ has at least
two vertices, it contains some $c_k$ with $k\ne j$. Then $x$ sees $c_k$.
Thus every vertex of $V_1$ has a neighbor in $C\cap V_2$.
By the definition of a 2-join, no vertex of $R_1$ has a neighbor in
$V_2$. Hence $R_1=\emptyset$.
Suppose $c_i\in C\cap V_1$. Since $V_1=U_1\sqcup W_1$, we may assume
$c_i\in U_1$ by interchanging the labels $U$ and $W$ on both sides
simultaneously if necessary. Since $C$ is a clique and the neighborhood
of $c_i$ in $V_2$ is $U_2$, we have $C\cap V_2\subseteq U_2$.
Now take any vertex of the nonempty set $W_1$. It has a neighbor in
$C\cap V_2$, contradicting the absence of edges between $W_1$ and $U_2$.
Hence $C\subseteq V_2$.
Now take $x\in U_1$ and $y\in W_1$, say $x\in B_i$ and $y\in B_j$.
Choose $k\notin\{i,j\}$, which is possible since $n\ge3$.
Then $c_k\in V_2$ is a common neighbor of $x$ and $y$,
contrary to the disjointness of $U_2$ and $W_2$.
Thus $G_n$ admits no $2$-join.

Deleting a clique leaves a vertex of each $X_i$, since $a_i,c_i$
are nonadjacent. The surviving part of $X$ is connected by rule (2).
For each $y\in Y_i$, rule (3) deletes edges from $y$ to at most
one of the $n-1$ other sets $X_j$. Since $n\ge3$, $y$ is complete
to some $X_j$ with $j\ne i$. Thus every remaining $y$ has a
neighbor in the surviving part of $X$, so no clique separates $G_n$.

Finally, $G_n$ has no even pair by Theorem~\ref{thm:er}.
In an even-pair skew-partition each of the two sets forming
the cutset would therefore be a clique. Their complete join
would be a clique cutset, a contradiction.
\end{proof}

\bibliographystyle{plain}
\bibliography{bibliography}

@article {AbrishamiChudnovskyTang2025,
    AUTHOR = {Abrishami, Tara and Chudnovsky, Maria and Tang, Yaqian},
     TITLE = {Even pairs in {B}erge graphs with no balanced skew-partitions},
   JOURNAL = {Discrete Math.},
  FJOURNAL = {Discrete Mathematics},
    VOLUME = {348},
      YEAR = {2025},
    NUMBER = {5},
     PAGES = {Paper No. 114388, 12},
      ISSN = {0012-365X,1872-681X},
   MRCLASS = {05C75},
  MRNUMBER = {4848497},
MRREVIEWER = {Ruifang\ Liu},
       DOI = {10.1016/j.disc.2024.114388},
       URL = {https://doi.org/10.1016/j.disc.2024.114388},
}

@misc {AIMPerfectGraphs2004,
    AUTHOR = {{American Institute of Mathematics}},
    TITLE = {{Perfect Graphs}},
    HOWPUBLISHED = {Workshop problem list, pp.~9--12},
    MONTH = {24 August},
    YEAR = {2004},
}

@article {Bert,
    AUTHOR = {Bertschi, Marc E.},
     TITLE = {Perfectly contractile graphs},
   JOURNAL = {J. Combin. Theory Ser. B},
  FJOURNAL = {Journal of Combinatorial Theory. Series B},
    VOLUME = {50},
      YEAR = {1990},
    NUMBER = {2},
     PAGES = {222--230},
      ISSN = {0095-8956,1096-0902},
   MRCLASS = {05C15 (05C75)},
  MRNUMBER = {1081226},
MRREVIEWER = {D.\ de Werra},
       DOI = {10.1016/0095-8956(90)90077-D},
       URL = {https://doi.org/10.1016/0095-8956(90)90077-D},
}

@article {ChudnovskyMaffraySeymourSpirkl2018,
     AUTHOR = {Chudnovsky, Maria and Maffray, Fr\'ed\'eric and Seymour, Paul
              and Spirkl, Sophie},
     TITLE = {Even pairs and prism corners in square-free {B}erge graphs},
   JOURNAL = {J. Combin. Theory Ser. B},
  FJOURNAL = {Journal of Combinatorial Theory. Series B},
    VOLUME = {131},
      YEAR = {2018},
     PAGES = {12--39},
      ISSN = {0095-8956,1096-0902},
   MRCLASS = {05C17},
  MRNUMBER = {3794140},
MRREVIEWER = {Douglas\ B.\ West},
       DOI = {10.1016/j.jctb.2018.01.003},
       URL = {https://doi.org/10.1016/j.jctb.2018.01.003},
}

@article {ChudnovskyMaffraySeymourSpirkl2018Corrigendum,
    AUTHOR = {Chudnovsky, Maria and Maffray, Fr\'{e}d\'{e}ric and Seymour, Paul and Spirkl, Sophie},
    TITLE = {Corrigendum to ``{Even pairs and prism corners in square-free {Berge} graphs}''},
    JOURNAL = {J. Combin. Theory Ser. B},
    VOLUME = {133},
    YEAR = {2018},
    PAGES = {259--260},
    DOI = {10.1016/j.jctb.2018.07.004},
    URL = {https://doi.org/10.1016/j.jctb.2018.07.004},
}

@article {strongperfect,
    AUTHOR = {Chudnovsky, Maria and Robertson, Neil and Seymour, Paul and
              Thomas, Robin},
     TITLE = {The strong perfect graph theorem},
   JOURNAL = {Ann. of Math. (2)},
  FJOURNAL = {Annals of Mathematics. Second Series},
    VOLUME = {164},
      YEAR = {2006},
    NUMBER = {1},
     PAGES = {51--229},
      ISSN = {0003-486X,1939-8980},
   MRCLASS = {05C17},
  MRNUMBER = {2233847},
MRREVIEWER = {Carsten\ Thomassen},
       DOI = {10.4007/annals.2006.164.51},
       URL = {https://doi.org/10.4007/annals.2006.164.51},
}

@misc {ChvatalPerfectProblems,
    AUTHOR = {Chv\'atal, Va\v{s}ek},
    TITLE = {Perfect problems},
    HOWPUBLISHED = {Online problem list, \S 5},
    YEAR = {2006},
    NOTE = {\url{https://users.encs.concordia.ca/~chvatal/perfect/problems.html}},
    URL = {https://users.encs.concordia.ca/~chvatal/perfect/problems.html},
}

@book {Cornuejols2001,
    AUTHOR = {Cornu\'ejols, G\'erard},
     TITLE = {Combinatorial optimization},
    SERIES = {CBMS-NSF Regional Conference Series in Applied Mathematics},
    VOLUME = {74},
      NOTE = {Packing and covering},
 PUBLISHER = {Society for Industrial and Applied Mathematics (SIAM),
              Philadelphia, PA},
      YEAR = {2001},
     PAGES = {xii+132},
      ISBN = {0-89871-481-8},
   MRCLASS = {90-02 (05-02 52C17 52C45 90C27 90C35)},
  MRNUMBER = {1828452},
MRREVIEWER = {Rainer\ Burkard},
       DOI = {10.1137/1.9780898717105},
       URL = {https://doi.org/10.1137/1.9780898717105},
}

@article {deFigueiredoMaffrayPorto1997,
     AUTHOR = {de Figueiredo, Celina M. H. and Maffray, Fr\'ed\'eric and
              Porto, Oscar},
     TITLE = {On the structure of bull-free perfect graphs},
   JOURNAL = {Graphs Combin.},
  FJOURNAL = {Graphs and Combinatorics},
    VOLUME = {13},
      YEAR = {1997},
    NUMBER = {1},
     PAGES = {31--55},
      ISSN = {0911-0119,1435-5914},
   MRCLASS = {05C15},
  MRNUMBER = {1435655},
MRREVIEWER = {Dieter\ Kratsch},
       DOI = {10.1007/BF01202235},
       URL = {https://doi.org/10.1007/BF01202235},
}

@article {DupontBouillardEtAl2025,
     AUTHOR = {Dupont-Bouillard, Alexandre and Fouilhoux, Pierre and Grappe,
              Roland and Lacroix, Mathieu},
     TITLE = {Contractions in perfect graphs},
   JOURNAL = {Discrete Appl. Math.},
  FJOURNAL = {Discrete Applied Mathematics. The Journal of Combinatorial
              Algorithms, Informatics and Computational Sciences},
    VOLUME = {377},
      YEAR = {2025},
     PAGES = {380--389},
      ISSN = {0166-218X,1872-6771},
   MRCLASS = {05C17},
  MRNUMBER = {4941141},
MRREVIEWER = {Uttam\ Kumar\ Gupta},
       DOI = {10.1016/j.dam.2025.07.022},
       URL = {https://doi.org/10.1016/j.dam.2025.07.022},
}

@incollection {EverettEtAl2001,
    AUTHOR = {Everett, Hazel and de Figueiredo, Celina M. H. and Linhares
              Sales, Cl\'audia and Maffray, Fr\'ed\'eric and Porto, Oscar
              and Reed, Bruce A.},
     TITLE = {Even pairs},
 BOOKTITLE = {Perfect graphs},
    SERIES = {Wiley-Intersci. Ser. Discrete Math. Optim.},
     PAGES = {67--92},
 PUBLISHER = {Wiley, Chichester},
      YEAR = {2001},
      ISBN = {0-471-48970-0},
   MRCLASS = {05C17 (05C15 05C85)},
  MRNUMBER = {1861358},
MRREVIEWER = {Irena\ C.\ Rusu},
}

@article {HHM1989,
    AUTHOR = {Hayward, Ryan and Ho\`ang, Ch\'inh and Maffray, Fr\'ed\'eric},
     TITLE = {Optimizing weakly triangulated graphs},
   JOURNAL = {Graphs Combin.},
  FJOURNAL = {Graphs and Combinatorics},
    VOLUME = {5},
      YEAR = {1989},
    NUMBER = {4},
     PAGES = {339--349},
      ISSN = {0911-0119,1435-5914},
   MRCLASS = {68Q25 (05C35 68R10)},
  MRNUMBER = {1032385},
MRREVIEWER = {Fabrizio\ Luccio},
       DOI = {10.1007/BF01788689},
       URL = {https://doi.org/10.1007/BF01788689},
}

@article {HHM1990,
    AUTHOR = {Hayward, Ryan and Ho\`ang, Chinh T. and Maffray, Fr\'{e}d\'{e}ric},
    TITLE = {Erratum to ``{Optimizing weakly triangulated graphs}''},
    JOURNAL = {Graphs Combin.},
    VOLUME = {6},
    YEAR = {1990},
    PAGES = {33--35},
    DOI = {10.1007/BF01787477},
    URL = {https://doi.org/10.1007/BF01787477},
}

@article {Hougardy1995,
   AUTHOR = {Hougardy, Stefan},
     TITLE = {Even and odd pairs in linegraphs of bipartite graphs},
   JOURNAL = {European J. Combin.},
  FJOURNAL = {European Journal of Combinatorics},
    VOLUME = {16},
      YEAR = {1995},
    NUMBER = {1},
     PAGES = {17--21},
      ISSN = {0195-6698,1095-9971},
   MRCLASS = {05C75},
  MRNUMBER = {1317198},
MRREVIEWER = {Dieter\ Kratsch},
       DOI = {10.1016/0195-6698(95)90085-3},
       URL = {https://doi.org/10.1016/0195-6698(95)90085-3},
}

@article {Hougardy2006,
   AUTHOR = {Hougardy, Stefan},
     TITLE = {Classes of perfect graphs},
   JOURNAL = {Discrete Math.},
  FJOURNAL = {Discrete Mathematics},
    VOLUME = {306},
      YEAR = {2006},
    NUMBER = {19-20},
     PAGES = {2529--2571},
      ISSN = {0012-365X,1872-681X},
   MRCLASS = {05C17},
  MRNUMBER = {2261918},
       DOI = {10.1016/j.disc.2006.05.021},
       URL = {https://doi.org/10.1016/j.disc.2006.05.021},
}

@article {KezdyScobee2001,
      AUTHOR = {K\'ezdy, Andr\'e{} E. and Scobee, Matthew},
     TITLE = {A proof of {H}ougardy's conjecture for diamond-free graphs},
   JOURNAL = {Discrete Math.},
  FJOURNAL = {Discrete Mathematics},
    VOLUME = {240},
      YEAR = {2001},
    NUMBER = {1-3},
     PAGES = {83--95},
      ISSN = {0012-365X,1872-681X},
   MRCLASS = {05C75 (05C38)},
  MRNUMBER = {1855047},
       DOI = {10.1016/S0012-365X(00)00113-8},
       URL = {https://doi.org/10.1016/S0012-365X(00)00113-8},
}

@article {LagoutteTrunck2016,
    AUTHOR = {Lagoutte, Aur\'elie and Trunck, Th\'eophile},
     TITLE = {Clique-stable set separation in perfect graphs with no
              balanced skew-partitions},
   JOURNAL = {Discrete Math.},
  FJOURNAL = {Discrete Mathematics},
    VOLUME = {339},
      YEAR = {2016},
    NUMBER = {6},
     PAGES = {1809--1825},
      ISSN = {0012-365X,1872-681X},
   MRCLASS = {05C17 (05C69 05C70 05C75)},
  MRNUMBER = {3477111},
MRREVIEWER = {David\ Burns},
       DOI = {10.1016/j.disc.2016.02.005},
       URL = {https://doi.org/10.1016/j.disc.2016.02.005},
}

@article {LinharesSalesMaffray1998,
       AUTHOR = {Linhares Sales, Cl\'audia and Maffray, Fr\'ed\'eric},
     TITLE = {Even pairs in claw-free perfect graphs},
   JOURNAL = {J. Combin. Theory Ser. B},
  FJOURNAL = {Journal of Combinatorial Theory. Series B},
    VOLUME = {74},
      YEAR = {1998},
    NUMBER = {2},
     PAGES = {169--191},
      ISSN = {0095-8956,1096-0902},
   MRCLASS = {05C17},
  MRNUMBER = {1654141},
MRREVIEWER = {G.\ Ravindra},
       DOI = {10.1006/jctb.1998.1841},
       URL = {https://doi.org/10.1006/jctb.1998.1841},
}

@article {dartfree,
    AUTHOR = {{Linhares Sales}, Cl\'audia and Maffray, Fr\'ed\'eric},
     TITLE = {On dart-free perfectly contractile graphs},
   JOURNAL = {Theoret. Comput. Sci.},
  FJOURNAL = {Theoretical Computer Science},
    VOLUME = {321},
      YEAR = {2004},
    NUMBER = {2-3},
     PAGES = {171--194},
      ISSN = {0304-3975,1879-2294},
   MRCLASS = {05C17 (68R10)},
  MRNUMBER = {2076143},
MRREVIEWER = {Dieter\ Kratsch},
       DOI = {10.1016/j.tcs.2003.11.026},
       URL = {https://doi.org/10.1016/j.tcs.2003.11.026},
}

@article {LinharesSalesMaffrayReed1997,
      AUTHOR = {{Linhares Sales}, Cl\'audia and Maffray, Fr\'ed\'eric and Reed,
              Bruce},
     TITLE = {On planar perfectly contractile graphs},
   JOURNAL = {Graphs Combin.},
  FJOURNAL = {Graphs and Combinatorics},
    VOLUME = {13},
      YEAR = {1997},
    NUMBER = {2},
     PAGES = {167--187},
      ISSN = {0911-0119,1435-5914},
   MRCLASS = {05C75},
  MRNUMBER = {1451490},
MRREVIEWER = {Mark\ C.\ Ginn},
       DOI = {10.1007/BF03352994},
       URL = {https://doi.org/10.1007/BF03352994},
}

@article {LinharesSalesMaffrayReed2008,
    AUTHOR = {{Linhares Sales}, Cl\'{a}udia and Maffray, Fr\'{e}d\'{e}ric and Reed, Bruce},
    TITLE = {On planar quasi-parity graphs},
    JOURNAL = {SIAM J. Discrete Math.},
    VOLUME = {22},
    YEAR = {2008},
    PAGES = {329--347},
    DOI = {10.1137/060672649},
    URL = {https://doi.org/10.1137/060672649},
}

@article {Maffray2015SquareFree,
    AUTHOR = {Maffray, Fr\'{e}d\'{e}ric},
    TITLE = {Even pairs in square-free {Berge} graphs},
    JOURNAL = {Electron. Notes Discrete Math.},
    VOLUME = {49},
    YEAR = {2015},
    PAGES = {173--180},
    DOI = {10.1016/j.endm.2015.06.026},
    URL = {https://doi.org/10.1016/j.endm.2015.06.026},
}

@article {MaffrayTrotignon2006,
     AUTHOR = {Maffray, Fr\'ed\'eric and Trotignon, Nicolas},
     TITLE = {A class of perfectly contractile graphs},
   JOURNAL = {J. Combin. Theory Ser. B},
  FJOURNAL = {Journal of Combinatorial Theory. Series B},
    VOLUME = {96},
      YEAR = {2006},
    NUMBER = {1},
     PAGES = {1--19},
      ISSN = {0095-8956,1096-0902},
   MRCLASS = {05C85 (05C17)},
  MRNUMBER = {2185975},
MRREVIEWER = {Dieter\ Kratsch},
       DOI = {10.1016/j.jctb.2005.06.011},
       URL = {https://doi.org/10.1016/j.jctb.2005.06.011},
}

@incollection {Trotignon2015PerfectGraphs,
    AUTHOR = {Trotignon, Nicolas},
     TITLE = {Perfect graphs},
 BOOKTITLE = {Topics in chromatic graph theory},
    SERIES = {Encyclopedia Math. Appl.},
    VOLUME = {156},
     PAGES = {137--160},
 PUBLISHER = {Cambridge Univ. Press, Cambridge},
      YEAR = {2015},
      ISBN = {978-1-107-03350-4},
   MRCLASS = {05C17 (05C15 05C69)},
  MRNUMBER = {3380170},
}

@misc {UlamAIM0271,
    AUTHOR = {{Ulam}},
    TITLE = {A 21-vertex counterexample via the complement of the {WBGKSF}},
    HOWPUBLISHED = {\href{https://huggingface.co/datasets/ulamai/UnsolvedMath/tree/af14f5cf8bea73caa1f7d1ca3daf25515c1bd0f3}{UnsolvedMath}, record {AIM-COMBINATORICS-0271}},
    YEAR = {2026},
    NOTE = {Unrefereed {AI}-generated report. \url{https://huggingface.co/datasets/ulamai/UnsolvedMath}},
    URL = {https://huggingface.co/datasets/ulamai/UnsolvedMath/tree/af14f5cf8bea73caa1f7d1ca3daf25515c1bd0f3},
}
\end{document}